\documentclass[11pt]{article}
\usepackage{cmap}
\usepackage[T1]{fontenc}
\usepackage{lmodern}
\usepackage{amsmath,amssymb,amsthm}
\usepackage{array}
\usepackage{booktabs}
\usepackage{longtable}
\usepackage{graphicx}
\usepackage[margin=1.15in]{geometry}
\usepackage{microtype}
\usepackage{needspace}
\usepackage[section]{placeins}
\usepackage[font=small,labelfont=bf,labelsep=period]{caption}
\usepackage[dvipsnames]{xcolor}
\usepackage[
  backend=biber,
  style=alphabetic,
  sorting=nyt,
  maxbibnames=99,
  maxalphanames=4,
  natbib=true
]{biblatex}
\appto{\bibsetup}{\raggedright}
\AtBeginBibliography{%
  \rightskip=0pt plus 12em\relax
  \parfillskip=0pt\relax}
\usepackage{aliascnt}
\usepackage{hyperref}
\usepackage[noabbrev,capitalise]{cleveref}
\graphicspath{{figures/}}
\numberwithin{equation}{section}

\newtheorem{theorem}{Theorem}[section]
\newaliascnt{proposition}{theorem}
\newtheorem{proposition}[proposition]{Proposition}
\aliascntresetthe{proposition}
\newaliascnt{lemma}{theorem}
\newtheorem{lemma}[lemma]{Lemma}
\aliascntresetthe{lemma}
\newaliascnt{corollary}{theorem}
\newtheorem{corollary}[corollary]{Corollary}
\aliascntresetthe{corollary}
\newaliascnt{conjecture}{theorem}

\aliascntresetthe{conjecture}
\theoremstyle{definition}
\newaliascnt{definition}{theorem}

\aliascntresetthe{definition}
\newaliascnt{example}{theorem}

\aliascntresetthe{example}
\theoremstyle{remark}
\newaliascnt{remark}{theorem}
\newtheorem{remark}[remark]{Remark}
\newtheorem*{remark*}{Remark}
\aliascntresetthe{remark}
\crefname{theorem}{\mbox{Theorem}}{\mbox{Theorems}}
\Crefname{theorem}{\mbox{Theorem}}{\mbox{Theorems}}
\crefname{proposition}{\mbox{Proposition}}{\mbox{Propositions}}
\Crefname{proposition}{\mbox{Proposition}}{\mbox{Propositions}}
\crefname{lemma}{\mbox{Lemma}}{\mbox{Lemmas}}
\Crefname{lemma}{\mbox{Lemma}}{\mbox{Lemmas}}
\crefname{corollary}{\mbox{Corollary}}{\mbox{Corollaries}}
\Crefname{corollary}{\mbox{Corollary}}{\mbox{Corollaries}}
\crefname{conjecture}{\mbox{Conjecture}}{\mbox{Conjectures}}
\Crefname{conjecture}{\mbox{Conjecture}}{\mbox{Conjectures}}
\crefname{definition}{\mbox{Definition}}{\mbox{Definitions}}
\Crefname{definition}{\mbox{Definition}}{\mbox{Definitions}}
\crefname{example}{\mbox{Example}}{\mbox{Examples}}
\Crefname{example}{\mbox{Example}}{\mbox{Examples}}
\crefname{remark}{\mbox{Remark}}{\mbox{Remarks}}
\Crefname{remark}{\mbox{Remark}}{\mbox{Remarks}}
\crefname{section}{\mbox{Section}}{\mbox{Sections}}
\Crefname{section}{\mbox{Section}}{\mbox{Sections}}
\crefname{appendix}{\mbox{Appendix}}{\mbox{Appendices}}
\Crefname{appendix}{\mbox{Appendix}}{\mbox{Appendices}}
\crefname{figure}{\mbox{Figure}}{\mbox{Figures}}
\Crefname{figure}{\mbox{Figure}}{\mbox{Figures}}
\crefname{table}{\mbox{Table}}{\mbox{Tables}}
\Crefname{table}{\mbox{Table}}{\mbox{Tables}}

\newcommand{\NA}{\mathrm{NA}}
\newcommand{\C}{\mathbb C}
\newcommand{\XX}{\mathcal X}
\newcommand{\LL}{\mathcal L}
\newcommand{\OO}{\mathcal O}
\newcommand{\ZZ}{\mathbb Z}
\newcommand{\ord}{\operatorname{ord}}
\newcommand{\Div}{\operatorname{div}}
\newcommand{\DF}{\mathrm{DF}}
\newcommand{\NR}{N_{\mathbb R}(T)}
\newcommand{\red}{\mathrm{red}}
\newcommand{\fM}{\mathbf{K}}
\newcommand{\fJ}{\mathbf{J}}
\newcommand{\fE}{\mathbf{E}}
\newcommand{\fH}{\mathbf{H}}
\newcommand{\fI}{\mathbf{I}}
\newcommand{\Hilb}{\mathrm{Hilb}}
\newcommand{\FS}{\mathrm{FS}}
\newcommand{\ce}{C_{\mathrm{ext}}}
\newcommand{\A}{\mathbb A}
\newcommand{\PP}{\mathbb P}
\newcommand{\dd}{i\partial\bar\partial}

\title{A Note on CscK Metrics from Uniform \(K\)-Stability}
\author{%
Shaosai Huang\thanks{Kspectra Research Inc., 4789 Yonge Street, Toronto, Ontario,
M2N~0G3, Canada.\newline Email: \texttt{arthur.foxie.huang@kspectra.ai}.}}
\date{22 December 2026}
\hypersetup{colorlinks=true,linkcolor=MidnightBlue,citecolor=OliveGreen,urlcolor=BrickRed,
pdftitle={A Note on CscK Metrics from Uniform K-Stability},
pdfauthor={Shaosai Huang},
pdfsubject={Existence of cscK metrics under reduced uniform K-stability along the Chen-Cheng continuity path and the pseudo-Calabi flow},
pdfkeywords={uniform K-stability, constant scalar curvature Kahler metrics, continuity path, pseudo-Calabi flow, test configurations, Mabuchi K-energy},
pdflang={en-GB}}
\renewcommand{\Re}{\operatorname{Re}}

\makeatletter
\patchcmd{\@maketitle}{\vskip 2em}{\vskip .65em}{}{}
\makeatother
\begin{document}
\maketitle
\vspace{-12pt}
{\raggedleft\small\itshape\textemdash\ to Sophie.\par}

\begin{abstract}
Let \((X, L)\) be a polarized projective manifold. For each sufficiently
large and divisible \(k\) and each prescribed length \(S_k>0\), we
construct a finite list of test configurations from weighted flags.
Given any suitably invariant Kähler potential \(y\) with vanishing
Monge--Ampère energy, Mabuchi \(K\)-energy \(\mathbf K(y)\le 0\) and
\(R=\sup_X y\gg 0\), the Hilbert norm of \(y\) on \(H^0(X,kL)\) and
\(R\) select a test configuration \(\mathcal X\) from this list.
To construct each test configuration in the list, we shift the flag
polarization towards the product polarization before adding the log
discrepancy term. The finite generation theorem for log canonical rings
then yields an ample model.
We show that the normalized weak geodesic ray determined by \(\mathcal X\) stays
\(O(s/\sqrt{k})\)-close to the geodesic segment \(\gamma_s\) from \(0\)
to \(y\) in the \(d_1\)-distance for \(s\le S_k\). Moreover, the
non-Archimedean \(K\)-energy of \(\mathcal X\) is at most
\(\mathbf K(y)/R+O(k^{-1/2})\), while its reduced \(J\)-norm is at least
the reduced supremum of \(y\) divided by \(R\), minus \(O(k^{-1/2})\).
Applied to the Chen--Cheng continuity path and the pseudo-Calabi flow,
this gives alternative proofs that reduced uniform \(K\)-stability implies
the existence of a constant scalar curvature Kähler (cscK) metric.
The proofs avoid passing to a limiting geodesic ray and then
approximating it by test configurations.
\end{abstract}

\setlength{\abovedisplayskip}{8pt plus 2pt minus 4pt}
\setlength{\belowdisplayskip}{8pt plus 2pt minus 4pt}
\setlength{\belowdisplayshortskip}{5pt plus 2pt minus 2pt}

\section{Introduction}\label{sec:intro}
Let \((X,L)\) be a connected polarized complex projective manifold of
dimension \(n\ge1\). Can a single Kähler metric yield a test configuration
that violates a proposed uniform \(K\)-stability bound? We study this
question under the symmetry assumptions of \eqref{eq:na-stability}.

\subsection{Stability as a Slope at Infinity}
Fix a Kähler form \(\omega\) with \([\omega/2\pi]=c_1(L)\).
Its potentials form the infinite-dimensional manifold
\begin{equation}\label{eq:potentials}
 \mathcal H_\omega
 =\bigl\{u\in C^\infty(X,\mathbb R)\mid
          \omega_u\mathrel{:=}\omega+\dd u>0\bigr\}.
\end{equation}
Each metric in \([\omega]\) determines \(u\) up to a constant. Since
adding a constant shifts the Monge--Ampère energy \(\fE\)
\eqref{eq:monge-ampere} by the same amount, we can uniquely
\emph{normalize} \(u\) by \(\fE(u)=0\).

Measuring the velocity \(\dot u_s=\partial_s u_s\) of a smooth path in
\(L^p\) for the probability measure \eqref{eq:volume} gives the distances
\(d_p\), \(p=1,2\), in \eqref{eq:distances}. Mabuchi's \(L^2\) metric
\cite{mab87,semmes,don99} has nonpositive curvature in the Alexandrov
sense \cite{cch}. The \(d_1\)-completion \(\mathcal E^1\) consists of
\(\omega\)-plurisubharmonic potentials of finite Monge--Ampère energy
\cite{gz07,darvas}. Weak geodesics between smooth potentials have
constant speed for both \(d_1\) and \(d_2\) \cite{chen,darvas}.

Mabuchi's \(K\)-energy \(\fM\) \cite{mabuchi} vanishes at \(0\) and
is convex along weak geodesics \cite{bb,bdl}. For \(v\in C^\infty(X,\mathbb R)\), its first variation is
\begin{equation}\label{eq:mabuchi-variation}
 \left.\frac{d}{ds}\right|_{s=0}\fM(u+sv)
 =\frac{1}{V_\omega}\int_X v\,(\bar S-S_{\omega_u})\,\omega_u^n ,
\end{equation}
where \(V_\omega=\int_X\omega^n\) and \(\bar S\) is the mean scalar curvature.
Thus \(\omega_u\) is cscK precisely when \(u\) is critical for \(\fM\),
in which case \(u\) minimizes \(\fM\).

Normalized cscK potentials, when they exist, form a single
\(\operatorname{Aut}^0(X)\)-orbit \cite{bb}. This orbit may have infinite
\(d_1\)-diameter, although \(\fM\) is constant on it. For
\(\sigma\in\operatorname{Aut}^0(X)\), let \(\sigma\cdot u\) be the normalized
potential of \(\sigma^*\omega_u\). A cscK metric exists exactly when \(\fM\)
is \emph{proper modulo automorphisms} \cite{bdl2,dr,cc2,cc3}, meaning that
for some \(\delta_{\mathrm{an}}>0\) and \(C_{\mathrm{an}}\), every normalized \(u\) satisfies
\begin{equation}\label{eq:properness}
 \fM(u)\ge\delta_{\mathrm{an}}\inf_{\sigma\in\operatorname{Aut}^0(X)}
 d_1(0,\sigma\cdot u)-C_{\mathrm{an}} .
\end{equation}
Berman, Darvas and Lu \cite[Theorem~1.5]{bdl2} proved necessity using
Aubin's functional \(\fJ\) \eqref{eq:aubin}, which is comparable to \(d_1(0,\cdot)\) on
normalized potentials up to additive and multiplicative constants \cite{dr}.
Chen and Cheng \cite{cc2,cc3} proved sufficiency. Since \(\fM\) is bounded below,
the Futaki character vanishes \cite{mabuchi}, so \eqref{eq:properness}
lets us recentre a minimizing sequence in a \(d_1\)-ball. Entropy compactness
and lower semicontinuity give a minimizer in \(\mathcal E^1\)
\cite{bbegz,bdl,dr}, which is smooth by Chen and Cheng's estimates
\cite[Theorem~1.5, arXiv numbering here and below]{cc2}.

On a normalized weak geodesic ray \(u_s\) from \(0\) with affine parameter
\(s\ge0\), we have \(d_1(0,u_s)=s\,d_1(0,u_1)\) and \(\sup_Xu_s=s\sup_Xu_1\)
\cite[Proposition~1.10]{bbj} (see \eqref{eq:p3-S-linear}). By convexity,
\(\fM(u_s)/s\) is nondecreasing for \(s>0\). A negative limit rules out
a minimizer. Under \eqref{eq:properness} the limit is at least
\(\delta_{\mathrm{an}}\) times the rate of escape from the orbit of \(0\).

Which rays can we test algebraically? A normal ample test configuration
\((\XX,\LL)\) is a \(\C^*\)-equivariant degeneration of \((X,L)\) over
\(\C\) with \(\XX\) normal and \(\LL\) relatively ample \cite{don,bhj}
(see \cref{sec:s2-tc}). We write \(\XX\) when \(\LL\) is clear.
Its weak geodesic ray \(u_s^{\XX}\) starts at \(0\) \cite{ps}.
The base coordinate \(\tau\) fixes the affine parameter
\(s=-\log|\tau|^2\to\infty\) as \(\tau\to0\). If the central fibre
\(\XX_0\) is reduced, the slope of \(\fM\) along this ray is the
\emph{Donaldson--Futaki invariant} \(\DF(\XX,\LL)\) \eqref{eq:df}
\cite{bhj,li}. For a product, this is the rate of change of \(\fM\)
along a one-parameter group of automorphisms, given by the Futaki
character \cite{mabuchi,don}.

\(K\)-semistability requires \(\DF\ge0\) on all normal ample test configurations,
and \(K\)-stability requires \(\DF>0\) on every nontrivial one, including
products acting nontrivially on \(X\) \cite{bhj}. \emph{Uniform \(K\)-stability}
compares \(\DF\) with the unreduced rate of escape, requiring
\(\DF\ge\delta\lim_{s\to\infty}\fJ(u_s^{\XX})/s\)
for a common \(\delta>0\) \cite{der,bhj}.

In the formalism of Boucksom, Hisamoto and Jonsson \cite{bhj}, a test
configuration defines a non-Archimedean metric on \(L\). Its \(K\)-energy
and \(J\)-norm \eqref{eq:s2-na} give the slopes at infinity even for
nonreduced central fibres \cite[Theorem~1.7(2) and Proposition~2.38]{li},
\[
 \lim_{s\to\infty}\frac{\fM(u_s^{\XX})}s=\fM^{\NA}(\XX,\LL)\le\DF(\XX,\LL),\qquad
 \lim_{s\to\infty}\frac{\fJ(u_s^{\XX})}s=\fJ^{\NA}(\XX,\LL).
\]
On the normalized ray, \(\sup_Xu_s^{\XX}\) is linear in \(s\) and differs
from \(\fJ(u_s^{\XX})\) by \(O(1)\) \eqref{eq:sup-comparison}.
Hence \(\sup_Xu_s^{\XX}=s\,\fJ^{\NA}(\XX,\LL)\) for every \(s\ge0\).

For sufficiently divisible \(d\), normalized base change of degree \(d\)
removes the fibre multiplicities causing the gap \(\DF-\fM^{\NA}\)
and scales \(\fM^{\NA}\) and \(\fJ^{\NA}\) by \(d\)
\cite[Propositions~7.15 and~7.16]{bhj}. Thus uniform \(K\)-stability means
\(\fM^{\NA}\ge\delta\fJ^{\NA}\). If \(\operatorname{Aut}^0(X)\) is trivial,
\eqref{eq:properness} implies this, possibly with a different constant
\cite{dr,bhj2}.

Let \(G\subset\operatorname{Aut}^0(X,L)\) be a connected reductive algebraic
subgroup with maximal compact subgroup \(K\) and put \(T=Z(G)^\circ\).
The reduced \(J\)-norm \(\fJ_T^{\NA}\) is the infimum of \(\fJ^{\NA}\)
over real \(T\)-twists \eqref{eq:na-reduced} \cite{his,li}. If \(\XX\) is
\(T\)-equivariant and the compact torus \(T_c=T\cap K\) fixes the reference metric, the reduced
supremum \eqref{eq:s2-sup} satisfies \(\hat\fJ_T(u_s^{\XX})=s\,\fJ_T^{\NA}(\XX,\LL)\)
for \(s\ge0\) (proof after~\eqref{eq:p3-twisted-S}).
Reduced uniform \(K\)-stability requires \(\DF\ge\delta\fJ_T^{\NA}\)
with a common \(\delta>0\) for all normal ample \(G\)-equivariant test
configurations, including products. Equivalently, by \eqref{eq:s2-base-change},
\begin{equation}\label{eq:na-stability}
 \fM^{\NA}(\XX,\LL)\ge\delta\,\fJ_T^{\NA}(\XX,\LL).
\end{equation}
For reductive \(G=\operatorname{Aut}^0(X,L)\), properness implies
\eqref{eq:na-stability} \cite{his,li,tru}. The converse is the uniform Yau--Tian--Donaldson problem \cite{yau,tian,don}.

How can algebraic tests control all directions at infinity? Boucksom and
Jonsson's \(\widehat K\)-polystability criterion \cite[Theorem~A]{bjytd}
tests \(\fM^{\NA}\ge0\) on \emph{all} non-Archimedean metrics of finite
Monge--Ampère energy, with equality only for real product metrics.

Suppose \(\fM\) is \(T\)-invariant and properness modulo \(T\) fails
on \(K\)-invariant potentials. Li \cite[proof of Proposition~6.2]{li}
extracts a ray of nonpositive \(K\)-energy slope from segments joining
\(0\) to recentred potentials, using compactness for potentials of
bounded entropy \eqref{eq:entropy} \cite{chenmab,bbegz}. The ray may be transcendental. Returning to algebraic
directions requires an upper bound on the non-Archimedean entropy
\eqref{eq:na-entropy} of the approximating test configurations. Lower
semicontinuity gives only the opposite bound. Trusiani proves entropy convergence
for special Fujita approximations \cite[Corollary~A]{tru}, confirming the
uniform Yau--Tian--Donaldson conjecture \cite[Theorem~A]{tru}.

\subsection{Test Configurations from a Single Potential}\label{sec:standing-data}
We select a test configuration from one potential without assuming
stability. Our standing data are \((X,L,G,K)\), a \(G\)-linearization of
\(rL\) for some \(r\ge1\) \cite[Theorem~2.14]{brion} and a \(K\)-invariant
positive metric \(\phi_0\) on \(L\). Set \(\omega=\dd\phi_0\).

For normalized \(u\), the supremum \(\hat\fJ(u)=\sup_Xu\) is
comparable to \(d_1(0,u)\) up to additive and multiplicative constants
\eqref{eq:sup-comparison}--\eqref{eq:d1-sup}. Its infimum over the normalized
\(T\)-orbit is the \emph{reduced supremum} \(\hat\fJ_T(u)\) \eqref{eq:s2-sup}.
Write \(\Hilb_k\) for the Hermitian form on \(H^0(X,kL)\) in \eqref{eq:hilbert}.

\begin{figure}[t]
\centering
\includegraphics[width=\linewidth]{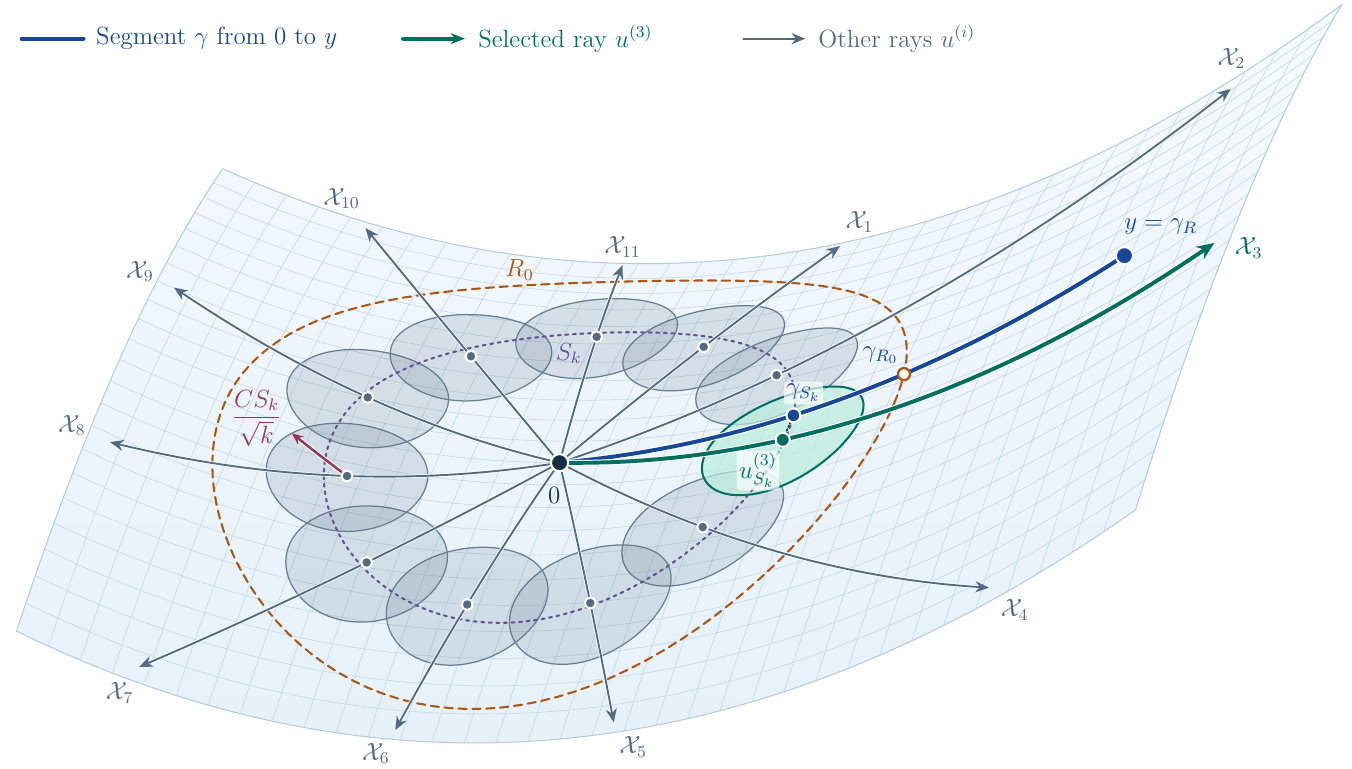}
\caption{Schematic view of \(\fE=0\), with normalized weak geodesic rays \(u^{(i)}=u^{\XX_i}\).
The contours mark \(s=S_k\) and \(s=R_0\). The closed \(d_1\)-ball of radius \(S_k\Psi_k\)
centred at \(u^{(3)}_{S_k}\) contains \(\gamma_{S_k}\).}
\label{fig:finite-rays}
\end{figure}

\Needspace{12\baselineskip}
\begin{samepage}
\begin{theorem}[Geodesic Approximation and Slope Comparison]\label{thm:main-selection}
There are \(C>0\) and \(k_{\min}\ge1\) depending only on the standing data.
For any multiple \(k\ge k_{\min}\) of \(r\) and any prescribed interval \([0,S_k]\) with \(S_k>0\),
one can choose a threshold \(R_0\ge\max\{k,S_k\}\) and a finite list \(\mathcal T_{k,S_k}\)
of normal ample \(G\)-equivariant test configurations.

Let \(y\in\mathcal H_\omega\) be normalized and \(K\)-invariant, with
\(R=\sup_X y\ge R_0\) and \(\fM(y)\le0\). Let \((\gamma_s)_{0\le s\le R}\) be the weak geodesic
from \(0\) to \(y\) with \(\sup_X\gamma_s=s\).
Then \(R\) and \(\Hilb_k(y)\) select \(\XX\in\mathcal T_{k,S_k}\).
For its normalized weak geodesic ray \(u_s^{\XX}\) from \(0\), with
\(s=-\log|\tau|^2\), we have
\begin{equation}\label{eq:selection-bounds}
\begin{aligned}
 d_1(u_s^{\XX},\gamma_s)&\le s\Psi_k\qquad(0\le s\le S_k),\\
 \frac{\hat\fJ_T(y)}R-\Psi_k &\le \fJ_T^{\NA}(\XX)\le1+\frac2k,\\
 \fM^{\NA}(\XX) &\le \frac{\fM(y)}R+\Psi_k,
\end{aligned}
\qquad \Psi_k=\frac C{\sqrt k}\,.
\end{equation}
\end{theorem}
\end{samepage}
We call the selected \(\XX\) an \emph{algebraic witness} for \(y\).
In \cref{fig:finite-rays} it is \(\XX_3\), whose ray follows the segment
towards \(y\) up to \(S_k\).

\Needspace{5\baselineskip}
Stability, however, depends on how the
\emph{same ray} behaves at infinity. Along the segment the reduced
supremum grows at rate \(\hat\fJ_T(y)/R\) (\cref{lem:sign-segment-bounds})
and the average \(K\)-energy slope is \(\fM(y)/R\). Up to \(\Psi_k\),
the ray has at least this growth rate and at most this \(K\)-energy
slope.

How can a comparison at a finite distance control the slope at infinity?
Closeness in \(d_1\) alone gives no upper bound on the entropy. We use
a small change of polarization both to construct the test configuration
and to control its \(K\)-energy.

\emph{A One-Sided Approximation.}
Comparing the Hilbert norms at \(0\) and \(y\) on \(H^0(X,kL)\) gives
a flag of eigenspaces. Up to a common shift, its weights are the
logarithms of the relative eigenvalues divided by \(R\) and rounded
down. Since the weights enter the Fubini--Study sum with a minus sign,
rounding alone raises the potential by at most \(s/k\).
For sufficiently large \(s\le R\), Berndtsson's estimates \cite{ber}
and the entropy bound from \(\fM(y)\le0\) let us shift the flag potential
by a constant so that it is bounded below by \(\gamma_s\) and lies within \(d_1\)-distance \(O(s/k)\) of \(\gamma_s\).
For ordered potentials, \(d_1\) is the difference of the Monge--Ampère energies.

\emph{An Ample Model.}
In their cscK criterion \cite[Theorem~1.6]{dz}, Darvas and Zhang test
\(G\)-uniform \(K\)-stability on log discrepancy models.
We use their log discrepancy
divisor \(B_Y\) \cite[(11)]{dz} on a log resolution \(Y\) of the flag ideal to account for
the non-Archimedean entropy. Adding \(B_Y/b\) directly to the flag polarization
\(U\) need not give a relatively semiample class, so we first shift \(U\)
towards the product polarization. With \(p_X\colon Y\to X\) the projection
and \(b>c>0\) integers, we take
\begin{equation}\label{eq:perturbation}
 \frac{D_Y}{b}
 =\left(1-\frac cb\right)U+\frac cb\,p_X^*L+\frac1b B_Y .
\end{equation}
In \(D_Y\), the new term \(c\,p_X^*L\) combines with \(-p_X^*K_X\) in
\(B_Y\) to give \(p_X^*(cL-K_X)\). Choosing \(c\) with
\(\operatorname{Ric}(\omega)+c\omega>0\) makes \(cL-K_X\) ample,
which is the positivity needed for the finite generation theorem
of Birkar, Cascini, Hacon and McKernan \cite[Theorem~1.2(3)]{bchm}.
The resulting adjoint model is a normal ample test configuration.

\emph{The Cost of the Shift.}
The fixed divisor of the adjoint linear series links the slope at
infinity to the entropy estimate in two ways. Since it is orthogonal to the moving
part, we can bound the \(K\)-energy slope in terms of the flag and
model potentials. Since it is effective, it controls the exponential integral
when we apply entropy duality as in Darvas and Zhang \cite[(4)]{dz}.

Although the shift is of order \(1/b\), the coefficients \(b\) and
\(b-c\) in the entropy comparison leave an extra term
\(c\fJ_\omega(\gamma_s)\) \eqref{eq:chen-omega} with no small factor. The same positivity
removes this term. We choose generators so that the model potential
dominates the flag potential, and this order, together with
\(\operatorname{Ric}(\omega)+c\omega>0\), gives a one-sided estimate for
Chen's functional that cancels it.

Only the flag error carries a coefficient that grows with \(b\). Thus the slope at infinity
is at most \(\fM(\gamma_s)/s\) plus \(O(b/k)\) from the flag and
\(O(1/b)\) from the model, uniformly in the flag and \(y\) for \(k\ge b^2\).
Convexity gives \(\fM(\gamma_s)/s\le\fM(y)/R\), and
\(b=\lfloor\sqrt k\rfloor\) balances the errors.

\emph{Why Finitely Many Models Suffice.}
Algebraic invariants can jump as the flag varies. For each flag \(F\)
we fix its model and choose a comparison parameter \(s_F\ge S_k\) large
enough for the slope and distance estimates. At the fixed parameter \(s_F\), the flag
potential depends continuously on the flag. Shifting the flag potential by a constant lets us use the model of \(F\)
for the pointwise comparison with nearby flags. The allowed flags form
finitely many compact families. A finite subcover gives the list, with
\(R_0\) the largest retained \(s_F\).
For \(R\ge R_0\), choose a neighbourhood containing the measured flag \(F'\) of \(y\)
and take the model attached to its centre. At the corresponding
parameter, the Monge--Ampère energy estimate
controls both the loss in reduced supremum and the distance to the
model ray. Since both geodesics start at \(0\), convexity of \(d_1\)
gives the approximation on all of \([0,S_k]\).

The list and \(R_0\) may depend on \(S_k\), and we give no effective bounds
(\cref{app:constants}). The constant \(C\) is independent of \(S_k\),
the flags and \(y\), so the maximum \(d_1\)-error tends to zero whenever
\(S_k=o(\sqrt k)\). The stability margin in \cref{cor:flow-convergence}
absorbs the slope errors. \Cref{rem:twisted-selection} extends the
comparison to twisted \(K\)-energies.

\Needspace{4\baselineskip}
\subsection{Existence, Convergence and the Reduced Quotient}
Reduced uniform \(K\)-stability rules out escape. Among smooth
\(K\)-invariant potentials, those with nonpositive \(K\)-energy have
bounded reduced supremum.

\Needspace{5\baselineskip}
\begin{corollary}[Existence and Convergence]\label{cor:flow-convergence}
Suppose \(\DF\ge\delta\fJ_T^{\NA}\) for some \(\delta>0\) on every
normal ample \(G\)-equivariant test configuration of every positive
exponent, including products. Then \(c_1(L)\) contains a cscK metric.
Starting from any Kähler form \(\omega'\) with \([\omega'/2\pi]=c_1(L)\), the pseudo-Calabi flow converges smoothly and exponentially to a
cscK metric.
\end{corollary}

For \(G=\operatorname{Aut}^0(X,L)\) reductive, the existence assertion
is the sufficiency direction of Trusiani's Theorem~A \cite{tru}.
Taking \(G=\{1\}\) gives the assertion for ordinary uniform \(K\)-stability.

To prove existence, choose \(k\) so large that \((1+\delta)\Psi_k<\delta/2\).
Testing on product configurations shows that \(\fM\) is \(T\)-invariant (\cref{lem:futaki-recentering}). A smooth \(K\)-invariant potential
of nonpositive \(K\)-energy and sufficiently large reduced supremum can
thus be recentred by \(T\) to give a normalized \(y\) with
\(\fM(y)\le0\) and \(\hat\fJ_T(y)/R\ge1/2\).
For the algebraic witness of \(y\), \eqref{eq:na-stability} and
\eqref{eq:selection-bounds} would give
\begin{equation*}
 \Psi_k<\delta(1/2-\Psi_k)\le\delta\fJ_T^{\NA}
 \le\fM^{\NA}\le\Psi_k ,
\end{equation*}
a contradiction. Hence the sublevel set \(\{\fM\le0\}\) of normalized \(K\)-invariant
potentials is \(d_1\)-bounded modulo \(T\).

The two existence proofs use this bound in different ways. Chen
\cite{chenpath} introduced the continuity path used by Chen and Cheng
\cite{cc2,cc3}. For \(0<t<1\), uniqueness and twisted minimality place
its normalized solutions in this sublevel set (\cref{sec:path}). The pseudo-Calabi flow \cite{cz} from the reference
metric stays in it because the \(K\)-energy decreases \eqref{eq:drop}.
For this flow, Chen, Cheng and Xu \cite[Corollary~4.5]{ccx} need
a \(d_1\)-bound after recentring only along a sequence \(t_j\to\infty\).
This gives existence without proving global coercivity or constructing
a limiting geodesic ray.

\Needspace{4\baselineskip}
For the quotient estimate we can drop the stability hypothesis.
After recentring a sufficiently distant potential, \eqref{eq:selection-bounds}
gives a positive reduced \(J\)-norm. A sufficiently divisible normalized
base change makes the central fibre reduced, so that \(\fM^{\NA}=\DF\).

\Needspace{8\baselineskip}
\begin{corollary}[A Bound for the Reduced Quotient]\label{cor:main-destabilizing}
Suppose \(\fM\) is \(T\)-invariant. For each \(\varepsilon>0\) there
are a threshold \(R_0\) and a finite set \(\mathcal T\) of normal ample
\(G\)-equivariant test configurations with reduced central fibres.
For every smooth \(K\)-invariant Kähler potential \(u\) with
\(\fM(u)\le0\) and \(\hat\fJ_T(u)\ge R_0\), some \(\XX\in\mathcal T\) satisfies
\begin{equation}\label{eq:reduced-quotient}
 \fJ_T^{\NA}(\XX)>0,\qquad
 \frac{\DF(\XX)}{\fJ_T^{\NA}(\XX)}
 \le\frac{\fM(u)}{\hat\fJ_T(u)}+\varepsilon .
\end{equation}
\end{corollary}

Under equivariant \(K\)-semistability, the quotient \(\DF(\XX)/\fJ_T^{\NA}(\XX)\) in \eqref{eq:reduced-quotient} is nonnegative. Applied to the pseudo-Calabi
flow from \(0\), this gives the subexponential growth bound
\eqref{eq:growth}.

\subsection{Related Work and Organization}
In the Fano case, Chen, Donaldson and Sun proved the Yau--Tian--Donaldson conjecture
using conical Kähler--Einstein metrics \cite{cds1,cds2,cds3}. Li and Xu \cite{lx}
used the minimal model programme to construct special test configurations.
Aubin's path \cite{sze,ds} and the Kähler--Ricci flow \cite{csw} produce
degenerations directly.

These examples motivate our use of the Chen--Cheng continuity path
\cite{cc2,cc3} and the pseudo-Calabi flow \cite{cz}. The common input
is \cref{thm:main-selection}. After the preliminaries, \cref{sec:adjoint}
constructs an ample model from a fixed flag. \Cref{sec:segment} extracts
a flag from a potential, and \cref{sec:selection} combines the two
constructions. Under reduced uniform \(K\)-stability, \cref{thm:main-selection} then bounds the
reduced supremum along both families.

\Cref{sec:path,sec:flow} then give independent existence proofs, one
by continuity \cite{cc2,cc3} and one by convergence of the flow
\cite{ccx}. Once a cscK metric exists, the flow converges from every
smooth initial metric \cite[Corollary~1.3]{ccx}.

\setlength{\abovedisplayskip}{6pt plus 2pt minus 3.5pt}
\setlength{\belowdisplayskip}{6pt plus 2pt minus 3.5pt}
\setlength{\belowdisplayshortskip}{4pt plus 2pt minus 2pt}

\section{Preliminaries}\label{sec:prelim}
This section fixes notation and collects the facts we need. Two of them will be used repeatedly: for ordered potentials, the \(d_1\)-distance is a difference of Monge--Ampère energies, and under normalized base change, the non-Archimedean \(K\)-energy and the reduced \(J\)-norm both scale by the degree.
\subsection{Potentials and Functionals}\label{sec:s2-functionals}
Averaging a positive metric over \(K\) gives a reference metric \(\phi_0\)
as in \S\ref{sec:standing-data}. In a local frame we write
\(|f|^2_{\phi_0}=|f|^2e^{-\phi_0}\); recall that \(\omega=\dd\phi_0\).

For \(u\in\mathcal H_\omega\) as in \eqref{eq:potentials} and \(v\in C^\infty(X,\mathbb R)\), put
\begin{gather}
 V=(L^n),\quad V_\omega=\int_X\omega^n=(2\pi)^n V,\quad
 \nu_u=\omega_u^n/V_\omega,\quad \nu=\nu_0,\quad \rho=\operatorname{Ric}\omega,
 \label{eq:volume}\\
 \Delta_{\omega_u}=\operatorname{tr}_{\omega_u}\dd,\qquad
 |\partial v|^2_{\omega_u}=\operatorname{tr}_{\omega_u}
 (i\partial v\wedge\bar\partial v).
 \label{eq:operators}
\end{gather}

\smallskip\noindent\emph{Distances and the Monge--Ampère Energy.}
For \(p=1,2\) we measure speed and distance along smooth paths \(\gamma\)
from \(u\) to \(v\) in \(\mathcal H_\omega\) by
\begin{equation}\label{eq:distances}
 \|\dot\gamma_s\|_{p,\gamma_s}=\left(\int_X|\dot\gamma_s|^p\,d\nu_{\gamma_s}\right)^{1/p},\qquad
 d_p(u,v)=\inf_\gamma\int_0^1\|\dot\gamma_s\|_{p,\gamma_s}\,ds .
\end{equation}
The Monge--Ampère energy and Aubin's functionals are
\begin{gather}
 \fE(u)=\frac1{(n+1)V_\omega}\sum_{j=0}^n\int_Xu\,\omega_u^j\wedge\omega^{n-j},\qquad D\fE|_u(\dot u)=\int_X\dot u\,d\nu_u,
 \label{eq:monge-ampere}\\
 \fI(u)=\int_Xu\,d\nu-\int_Xu\,d\nu_u,\qquad \fJ(u)=\int_Xu\,d\nu-\fE(u).
 \label{eq:aubin}
\end{gather}
For a smooth closed real \((1,1)\)-form \(\eta\), Chen's functional
\cite{chenmab} satisfies
\begin{gather}
 \fJ_\eta(u)=\frac1{V_\omega}\sum_{i=0}^{n-1}\int_Xu\,\eta\wedge\omega_u^i\wedge\omega^{n-1-i}
 -\bar\eta\,\fE(u),\qquad
 \bar\eta=\frac n{V_\omega}\int_X\eta\wedge\omega^{n-1},
 \label{eq:s2-Jeta}\\
 \fJ_\omega(u)=\fI(u)-\fJ(u)=\fE(u)-\int_Xu\,d\nu_u .
 \label{eq:chen-omega}
\end{gather}
By integration by parts the mixed means in \eqref{eq:monge-ampere}
decrease with \(j\). The first exceeds their average \(\fE(u)\) by
\(\fJ(u)\), and the average exceeds the last by \(\fJ_\omega(u)\). Comparing the
coefficients of the successive differences gives
\begin{equation}\label{eq:s2-JJ}
 n^{-1}\fJ\le\fJ_\omega\le n\fJ .
\end{equation}
Both \(\fM\) and \(\fJ_\eta\) vanish at \(0\). Their first variations
are given by \eqref{eq:mabuchi-variation} and
\begin{equation}\label{eq:variations}
 D\fJ_\eta|_u(\dot u)=\int_X\dot u\,(\operatorname{tr}_{\omega_u}\eta-\bar\eta)\,d\nu_u .
\end{equation}
In terms of the relative entropy \(\fH\), Chen's formula \cite{chenmab}
and its twisted version read
\begin{gather}
 \fH(u)=\int_X\log(d\nu_u/d\nu)\,d\nu_u,\qquad
 \fM(u)=\fH(u)-\fJ_\rho(u),
 \label{eq:entropy}\\
 \fM_\alpha(u)=\fM(u)+\alpha\fJ_\omega(u)\qquad(\alpha\ge0).
 \label{eq:twisted-energy}
\end{gather}
We set \(\fH(u)=+\infty\) when \(\nu_u\) is not absolutely continuous with respect to \(\nu\).
Adding a constant to \(u\) adds the same constant to \(\fE(u)\) and leaves the other functionals unchanged.

The weak geodesic between smooth Kähler potentials is \(C^{1,1}\)
\cite{chen,ctw}. Along it \(\fE\) is affine \cite[Lemma~5.2(ii)]{dr}
and \(\fM_\alpha\) is convex for every \(\alpha\ge0\)
\cite{bb} (see also \cite[Theorems~2.3 and~4.7]{bdl}).
For ordered potentials \cite[Proposition~5.4]{dr} gives
\begin{equation}\label{eq:s2-d1}
 u\le u'\quad\Longrightarrow\quad d_1(u,u')=\fE(u')-\fE(u).
\end{equation}

\smallskip\noindent\emph{The Hilbert Norm and a Lower Bound for the \(K\)-Energy.}
By Berndtsson's estimate \cite[Lemma~4.1]{ber}, if a weight has curvature at least \(c_{\mathrm B}\omega\), with \(c_{\mathrm B}=c_{\mathrm B}(X,\omega)>0\) sufficiently large, then its adjoint Bergman density, measured in that weight, is bounded below by a uniform constant \(\delta_{\mathrm B}>0\)
(see the proof of \eqref{eq:p4-point}). Choose the least positive
integer \(k_0\) with \(k_0\omega+\rho\ge c_{\mathrm B}\omega\).
For \(k>k_0\) (or \(k\ge1\) if \(v=0\)), the Hermitian form \(\Hilb_k(v)\)
on \(H^0(X,kL)\) gives the squared Hilbert norm
\begin{equation}\label{eq:hilbert}
 \Hilb_k(v)(f,f)=\int_X|f|^2_{k\phi_0}\,e^{-(k-k_0)v}\,d\nu .
\end{equation}
With \(\bar\rho_j\) the mean of \(\operatorname{tr}_\omega(\rho+j\omega)\), we use the constants
\begin{equation}\label{eq:extension-constants}
 \bar S=\int_X S_\omega\,d\nu,\qquad\bar\rho_j=\bar S+nj,\qquad \ce=\max\{1,n!/(\delta_{\mathrm B}V_\omega)\}.
\end{equation}
For a closed real \((1,1)\)-form \(\eta\ge0\), the measures
\(\eta\wedge\omega_u^i\wedge\omega^{n-1-i}\) in \eqref{eq:s2-Jeta} are
positive, with total mass \(\int_X\eta\wedge\omega^{n-1}\), so
\begin{equation}\label{eq:p3-positive}
  \fJ_\eta(u)\le\bar\eta\sup_Xu\qquad(\fE(u)=0).
\end{equation}
Both \eqref{eq:s2-JJ} and \eqref{eq:p3-positive} extend to bounded
\(\omega\)-plurisubharmonic (\(\omega\)-psh) potentials. Taking
\(\eta=\rho+k_0\omega>0\) and using \(\fH,\fJ_\omega\ge0\) gives, for normalized \(v\),
\begin{equation}\label{eq:M-lower}
 \fM(v)=\fH(v)-\fJ_{\rho+k_0\omega}(v)+k_0\fJ_\omega(v)\ge-\bar\rho_{k_0}\sup_Xv .
\end{equation}

\smallskip\noindent\emph{Reduction and Order.}
The real cocharacter space of \(T\) and its maximal compact subtorus are
\begin{equation}\label{eq:torus}
 \NR=\operatorname{Hom}(\C^*,T)\otimes_{\mathbb Z}\mathbb R,\qquad
 T_c=\exp(i\NR).
\end{equation}
We identify
\(\operatorname{Lie}T\) with \(N_{\mathbb R}(T)\otimes_{\mathbb R}\mathbb C\),
so that \(\xi(e^\zeta)=\exp(\zeta\xi)\) for a cocharacter \(\xi\) and
\(\zeta\in\mathbb C\).
Since \(T_c\) is central, \(T_c K\) is compact, so maximality of \(K\)
gives \(T_c\subset K\) and hence \(T_c=T\cap K\).
For \(\sigma\in G\), we pull back the metric via the fixed linearization of
\(rL\) and divide the weight by \(r\). The pullback potential \(P_\sigma u\)
and its normalized representative \(\sigma\cdot u\) are
\begin{equation}\label{eq:lift}
 P_\sigma u=\sigma^*(\phi_0+u)-\phi_0=\phi_\sigma+u\circ\sigma,\qquad
 \sigma\cdot u=P_\sigma u-\fE(P_\sigma u),
\end{equation}
where \(\phi_\sigma=\sigma^*\phi_0-\phi_0\). Both are potentials for
\(\sigma^*\omega_u\). For any \(u\), define the \emph{normalized supremum}
\(\hat\fJ\), the reduced supremum \(\hat\fJ_T\) and the reduced Aubin functional
\(\fJ_T\) by
\begin{equation}\label{eq:s2-sup}
 \hat\fJ(u)=\sup_Xu-\fE(u),\qquad \hat\fJ_T(u)=\inf_{\sigma\in T}\hat\fJ(P_\sigma u),
 \qquad \fJ_T(u)=\inf_{\sigma\in T}\fJ(P_\sigma u).
\end{equation}
Replacing \(P_\sigma u\) by \(\sigma\cdot u\) gives the same infima since
\(\hat\fJ\) and \(\fJ\) ignore constants. The supremum and the \(\nu\)-mean differ by a bounded amount \cite[(27) and (29)]{dr}. Fix \(C_0\ge1\) so that
\begin{equation}\label{eq:sup-comparison}
 0\le\hat\fJ-\fJ\le C_0,\qquad 0\le\hat\fJ_T-\fJ_T\le C_0,\qquad
 \sup_X v\le C_0(1+d_1(0,v))\quad(\fE(v)=0).
\end{equation}
For normalized \(v\), the constant \(\sup_Xv\) dominates both \(0\)
and \(v\). By \eqref{eq:s2-d1} its \(d_1\)-distance from each is
\(\sup_Xv\). The triangle inequality gives
\begin{equation}\label{eq:d1-sup}
 d_1(0,v)\le2\sup_Xv=2\hat\fJ(v)\qquad(\fE(v)=0).
\end{equation}
Since \(P_\sigma u-P_\sigma u'=(u-u')\circ\sigma\), the supremum,
\(\nu\)-mean and \(\fE\) change by at most \(\|u-u'\|_\infty\).
Thus \(\hat\fJ_T\) and \(\fJ_T\) change by at most \(2\|u-u'\|_\infty\).
For bounded \(u\le u'\), pullback preserves the order, and a change of variables in the first variation of \(\fE\) shows that it also preserves the gap: \(\fE(P_\sigma u')-\fE(P_\sigma u)=\fE(u')-\fE(u)\). Since the supremum is
monotone and the gap is independent of \(\sigma\), taking infima gives
\begin{equation}\label{eq:gap-order}
 \hat\fJ_T(u')\ge\hat\fJ_T(u)-\big(\fE(u')-\fE(u)\big)\qquad(u\le u'\text{ bounded}).
\end{equation}
\subsection{Test Configurations and Their Slopes}\label{sec:s2-tc}
A test configuration \((\XX,\LL)\) of \((X,L)\) \cite{don,bhj} is
a flat projective morphism \(\pi\colon\XX\to\A^1=\C\), with a
\(\mathbb Q\)-line bundle \(\LL\), a \(\C^*\)-action lifting the scaling
action \(\tau\mapsto\lambda\tau\) on \(\A^1\), and a \emph{marking}, an equivariant
isomorphism \((X\times\C^*,p_X^*L)\to(\XX\setminus\XX_0,\LL)\).
Here \(p_X\) is the projection to \(X\). We write \(\XX\) for \((\XX,\LL)\) when \(\LL\) is clear.
The configuration is \emph{normal} if \(\XX\) is normal, and \emph{ample} if \(\LL\) is relatively ample.

We call the configuration \emph{\(G\)-equivariant of
exponent \(m\)} when \(G\) acts on \((\XX,m\LL)\) fibrewise,
commuting with \(\C^*\) and agreeing under the marking with a
linearization of \(mL\).
Unless otherwise stated, test configurations are normal and ample.
In the equivariant case we use the fixed linearization on a common
multiple of \(m\) and \(r\), adjusting by a character if necessary.

The \(\C^*\)-action moves the nonzero fibres but preserves \(\XX_0\).
Donaldson \cite[\S2]{don} defined the Donaldson--Futaki invariant
from the induced weights on \(H^0(\XX_0,k\LL_0)\). In our convention
\(\DF\) is minus twice the constant term in the asymptotic expansion
of the mean weight for sufficiently divisible \(k\)
\cite[Definitions~3.3, 3.6 and~3.10]{bhj}. For normal \(\XX\), the intersection
formula of Wang and Odaka \cite{wang,odaka}
(see \cite[Proposition~3.12(iv)]{bhj}) gives
\begin{equation}\label{eq:df}
 \DF(\XX,\LL)=\frac{K_{\bar\XX/\PP^1}\cdot\bar\LL^{\,n}}{V}
 +\bar S\,\frac{\bar\LL^{\,n+1}}{(n+1)V}
\end{equation}
on the compactification \((\bar\XX,\bar\LL)\) of \((\XX,\LL)\) over \(\PP^1\)
that is trivial at infinity.

Let \(W\) be a smooth model dominating \(X\times\A^1\) and \(\LL\) a
relatively nef \(\mathbb Q\)-line bundle on \(W\) identified with
\(L_{\A^1}=p_X^*L\) over \(\tau\ne0\) by the marking. We compactify by the
product at infinity. Writing \(\sup\) for the supremum of the
non-Archimedean metric of \(\LL\), we set
\begin{gather}
 \fE^{\NA}(\LL)=\frac{\LL^{n+1}}{(n+1)V},\qquad
 \fJ_\eta^{\NA}(\LL)=\frac{p_X^*[\eta/2\pi]\cdot\LL^n}V-\bar\eta\,\fE^{\NA}(\LL),
 \label{eq:na-energies}\\
 B_W=K_{W/(X\times\A^1)}+W_{0,\red}-W_0,\qquad
 \fH^{\NA}(\LL)=\frac{B_W\cdot\LL^n}V,
 \label{eq:na-entropy}\\
 \fM^{\NA}=\fH^{\NA}-\fJ_\rho^{\NA},\qquad
 \fJ^{\NA}=\sup-\fE^{\NA},\qquad
 \fM_\alpha^{\NA}=\fM^{\NA}+\alpha\fJ_\omega^{\NA}.
 \label{eq:s2-na}
\end{gather}
The formula for \(\fM^{\NA}\) is \cite[Definition~7.13, (7.8)]{bhj} rewritten using \(K^{\log}_{W/\PP^1}=p_X^*K_X+B_W\) and \([\rho/2\pi]=c_1(-K_X)\).
For a normal ample test configuration, \(\fM^{\NA}\le\DF\), with equality when the central fibre is reduced \cite[Proposition~7.15]{bhj}.

An ample test configuration determines a weak geodesic ray \cite{ps}.
To compute slopes we can also use any smooth \(S^1\)-invariant positive
metric on its polarization. Let \(\eta\) lie in the span of \(\omega\)
and \(\rho\). Along the resulting family of potentials, parametrized
by \(s=-\log|\tau|^2\), the slopes of \(\fE\), \(\fJ_\eta\),
\(\fJ\) and \(\fM\) are \(\fE^{\NA}\), \(\fJ_\eta^{\NA}\), \(\fJ^{\NA}\)
and \(\fM^{\NA}\), respectively \cite[Theorem~3.6]{bhj2}.
The formula for \(\fJ_\eta\) follows from those for the Ricci energy and \(\fI,\fJ\)
by linearity in \(\eta\) and
\(\fJ_\omega=\fI-\fJ\). In particular \(\fM_\alpha\) has slope
\(\fM_\alpha^{\NA}\) by \eqref{eq:twisted-energy} and \eqref{eq:s2-na}.
Our potentials, ray parameter and entropy are all twice those in the
unsquared convention of \cite{bhj2}, so the slopes agree.

\subsection{Twists and Base Change}\label{sec:s2-rays}
For a \(T\)-equivariant \((\XX,\LL)\), take \(k\) divisible by both \(r\) and the exponent.
The filtration weight of a nonzero section \(f\in H^0(X,kL)\) is
\begin{equation}\label{eq:weight}
 \operatorname{wt}_{\XX}(f)=\max\{\ell:\tau^{-\ell}f_{\XX}\in H^0(\XX,k\LL)\},
\end{equation}
where \(f_{\XX}\) corresponds to \(p_X^*f\) under the marking.
For the \(T\)-character decomposition \(f=\sum_\chi f_\chi\), twisting
by \(\xi\in\NR\) shifts the weights by the character pairings
\cite[Example~2.21]{li},
\begin{equation}\label{eq:s2-twist}
  \operatorname{wt}_\xi\Big(\sum_\chi f_\chi\Big)
 =\min_{f_\chi\ne0}\big(\operatorname{wt}_{\XX}(f_\chi)+\langle\chi,\xi\rangle\big).
\end{equation}
For real \(\xi\), the twist \((\XX,\LL)_\xi\) is the twisted
non-Archimedean metric \cite[Definition~2.20]{li}. For integral \(\xi\), it comes from the twisted test configuration \cite[Definition~2.18 and Lemma~2.19]{li}.

The reduced non-Archimedean \(J\)-norm is
\begin{equation}\label{eq:na-reduced}
 \fJ_T^{\NA}(\XX,\LL)=\inf_{\xi\in\NR}\fJ^{\NA}((\XX,\LL)_\xi).
\end{equation}
The function of \(\xi\) in \eqref{eq:na-reduced} is Lipschitz.
Indeed, for a fixed norm on \(\NR\), the weights of \(T\) on
\(H^0(X,kL)\) have dual norm at most \(C_Tk\). By \eqref{eq:s2-twist},
changing \(\xi\) to \(\xi'\) moves the supremum by at most
\(C_T\|\xi-\xi'\|\). The change in \(\fE^{\NA}\) is linear in
\(\xi-\xi'\) \cite[Lemma~2.23 and (60)]{li}. Hence rational twists
give the same infimum as real twists.

The \emph{normalized base change} \((\XX_d,\LL_d)\) of degree \(d\) is obtained by pulling back by \(\tau=\tau'^d\) and normalizing, keeping the induced polarization and marking. It scales the non-Archimedean metric,
its \(J\)-norm and its \(K\)-energy by \(d\)
\cite[\S6.3 and Propositions~7.8 and~7.14]{bhj}. An integral twist by \(\xi'\) becomes a twist
by \(d\xi'\), since the action on the old base is raised to the
\(d\)-th power. For a nonzero character section \(f_\chi\), the
homogenized weight \(\lim_{j\to\infty}\operatorname{wt}_{\XX}(f_\chi^j)/j\)
scales by \(d\), even though the integer weight \eqref{eq:weight} need
not. Thus a real twist by \(\xi/d\) before base change contributes \(d\langle\chi,\xi/d\rangle=\langle\chi,\xi\rangle\) after it.
Since \(\xi\mapsto\xi/d\) is onto, we obtain
\begin{equation}\label{eq:s2-base-change}
 \fJ^{\NA}\big((\XX_d,\LL_d)_\xi\big)=d\,\fJ^{\NA}\big((\XX,\LL)_{\xi/d}\big)
 \quad(\xi\in N_{\mathbb R}(T)),\qquad
 \fJ_T^{\NA}(\XX_d,\LL_d)=d\,\fJ_T^{\NA}(\XX,\LL).
\end{equation}
\subsection{Products and the Futaki Character}
Both existence proofs need to recentre potentials without changing
their \(K\)-energy. Testing opposite product configurations suffices.

\begin{lemma}\label{lem:futaki-recentering}
Suppose \(\DF\ge0\) on the products induced by all integral
cocharacters of \(T\), as is the case under reduced uniform \(K\)-stability.
Then the complex Futaki character \eqref{eq:futaki} vanishes on \(\operatorname{Lie}T\)
and \(\fM(\sigma\cdot u)=\fM(u)\) for every smooth Kähler potential
\(u\) and every \(\sigma\in T\).
\end{lemma}
\begin{proof}
\emph{The \(K\)-Energy Increment Is a Character.}
For \(\sigma\in T\), put
\begin{equation}\label{eq:increment}
 \mathfrak f(\sigma)=\fM(P_\sigma u)-\fM(u).
\end{equation}
In \eqref{eq:mabuchi-variation} the velocity, scalar curvature and volume
measure all pull back under \(\sigma\). Thus \(\mathfrak f(\sigma)\) is
independent of \(u\) \cite[Lemma~5.4.1]{mabuchi}. Since \(P_{\sigma\sigma'}u\)
and \(P_{\sigma'}P_\sigma u\) differ only by a constant, \(\mathfrak f\)
is a continuous homomorphism \(T\to\mathbb R\). It vanishes on \(T_c\),
which preserves the reference metric. Hence it descends to a linear
form \(\mathfrak f_*\) on \(\NR\cong T/T_c\), with
\begin{equation}\label{eq:real-character}
 \mathfrak f(\xi(e^s))=s\,\mathfrak f_*(\xi)
 \qquad(\xi\text{ a cocharacter},\ s\in\mathbb R).
\end{equation}

\smallskip\noindent\emph{Two Products.}
For a cocharacter \(\xi\colon\C^*\to T\), twist the trivial configuration
by \(\pm\xi\). On \(X\times\A^1\) the actions are \(\xi^{\pm1}\) on \(X\)
and multiplication on the base, with the fixed lift to \(p_X^*(rL)\).
The markings send \((x,\tau)\) to \((\xi(\tau)^{\pm1}x,\tau)\) in \(\XX^\pm\).
These products \((\XX^\pm,\LL^\pm)\) are smooth and ample with reduced
central fibre. Since \(\xi\) is central, both are \(G\)-equivariant of exponent \(r\). Twisting back by \(\mp\xi\) gives \(\fJ^{\NA}=0\) by
\eqref{eq:s2-twist}. Since the non-Archimedean Monge--Ampère energy
is at most the supremum \cite[Proposition~7.7(i) and~(ii)]{bj},
every twist has \(\fJ^{\NA}\ge0\). Thus \(\fJ_T^{\NA}(\XX^\pm)=0\),
and reduced uniform \(K\)-stability gives \(\DF(\XX^\pm)\ge0\).

\smallskip\noindent\emph{Opposite Slopes.}
On \(\LL^\pm\) take the pullback of the reference metric
with \(|\tau|^2\) added to its weight. It is smooth and
positive, and \(S^1\)-invariant since \(\xi(S^1)\subset T_c\subset K\).
Under the marking, its ray at \(s=-\log|\tau|^2\) satisfies
\begin{equation}\label{eq:product-ray}
 \varphi^\pm_s=P_{\xi(e^{\mp s/2})}0+e^{-s},\qquad
 \fM(\varphi^\pm_s)=\mathfrak f(\xi(e^{\mp s/2}))=\mp s\,\mathfrak f_*(\xi)/2 ,
\end{equation}
by \eqref{eq:increment} and \eqref{eq:real-character}.
Applying the slope formula \cite[Theorem~3.6]{bhj2} to \eqref{eq:product-ray}, and using \(\fM^{\NA}=\DF\) for reduced central fibres \cite[Proposition~7.15]{bhj}, we get \(\DF(\XX^\pm)=\mp\mathfrak f_*(\xi)/2\). Both are nonnegative, so
\(\mathfrak f_*(\xi)=0\). Integral cocharacters span
\(N_{\mathbb R}(T)\), hence \(\mathfrak f=0\) and
\(\fM(\sigma\cdot u)=\fM(P_\sigma u)=\fM(u)\) for every \(\sigma\in T\),
as \(\sigma\cdot u-P_\sigma u\) is constant.

\smallskip\noindent\emph{The Complex Character.}
For \(\varpi\in\operatorname{Lie}T\), let \(\varpi_X\) be the holomorphic vector field it induces on \(X\) and set \((\varpi_X)_{\mathbb R}=\varpi_X+\bar\varpi_X\).
The complex Futaki character is
\begin{equation}\label{eq:futaki}
 \mathfrak F(\varpi)=\int_X\varpi_X\big(\Delta_\omega^{-1}(S_\omega-\bar S)\big)\,d\nu .
\end{equation}
By Mabuchi's formula \cite[(5.1) and Theorem~5.3]{mabuchi},
\(\fM(P_{\exp(s\varpi)}0)-\fM(0)\) is a universal
nonzero multiple of \(s\operatorname{Re}\mathfrak F(\varpi)\) for real
\(s\). Since \(\exp(s(\varpi_X)_{\mathbb R})=\exp(s\varpi)\in T\),
this difference is \(\mathfrak f(\exp(s\varpi))=0\). Complex linearity
now gives \(\mathfrak F(\varpi)=\operatorname{Re}\mathfrak F(\varpi)
-i\operatorname{Re}\mathfrak F(i\varpi)=0\).
\end{proof}

\section{The Adjoint Model of a Fixed Flag}\label{sec:adjoint}

Inspired by Darvas and Zhang \cite[(11)]{dz}, we include the log discrepancy term \eqref{eq:na-entropy} in the adjoint divisor \eqref{eq:perturbation}.
The fixed divisor \(\Phi_W\) of the adjoint linear series serves two purposes: its orthogonality to \(A^n\) gives an intersection identity, and its effectivity controls an exponential integral. Together they let us compare the non-Archimedean \(K\)-energy
of the model with the \(K\)-energy at one point of a weak geodesic
segment with endpoints in \(\mathcal H_\omega\).

Throughout Sections~\ref{sec:adjoint}--\ref{sec:selection}, except in \cref{rem:twisted-selection},
set \(c=k_0\), with \(k_0\) as in \cref{sec:s2-functionals}. Fix an integer \(b>c\) and put
\begin{equation}\label{eq:theta}
 \theta=\rho+c\omega>0,\qquad \bar\theta=\bar\rho_c .
\end{equation}
Since \(\theta\) represents \(2\pi c_1(cL-K_X)\), the line bundle
\(cL-K_X\) is ample.

\subsection{The Adjoint Model and Its Fixed Divisor}\label{sec:p5-model}\label{sec:flag-data}
Take \(k\) divisible by \(r\) with \(kL\) very ample, equipped with the
induced \(G\)-linearization. A \emph{weighted flag} \(F\)
is an increasing sequence of subspaces \(F_\ell\subset H^0(X,kL)\) indexed by
\(\ell\in\mathbb Z_{\ge0}\), with \(F_0\ne0\) and \(F_\ell=H^0(X,kL)\) for large \(\ell\).
Choose a basis \((f_i)\) adapted to \(F\) and orthonormal for \(\Hilb_k(0)\).
Define the generator orders and the Fubini--Study potential by
\begin{equation}\label{eq:flag-potential}
 \ell_i=\min\{\ell:f_i\in F_\ell\},\qquad
 v_s(F)=k^{-1}\log\sum_i e^{-s\ell_i}|f_i|_{k\phi_0}^2,\qquad
 s=-\log|\tau|^2\ge0 .
\end{equation}
The orders have minimum zero. Their list with multiplicities is the
\emph{type} of \(F\). We use \(\tau^{\ell_i}\) for the generators below
and \(\tau^{-\ell}\) for the extension test \eqref{eq:weight}.
Write \(v_s=v_s(F)\). Assume henceforth in this section that \(F\) is
\(G\)-invariant. Let \(\mathfrak b_\ell\) be the base ideal of \(F_\ell\).
On \(X\times\A^1\) the flag ideal
\begin{equation}\label{eq:flag-ideal}
 \mathfrak a=(\tau^{\ell_i}f_i)_i=\sum_\ell\tau^\ell\mathfrak b_\ell
\end{equation}
is invariant under \(G\) and the scaling action of \(\C^*\). Take an
equivariant log resolution \(Y\) of the ideal and the central fibre,
isomorphic to the product over \(\tau\ne0\). Write \(\Div(\mathfrak a)\)
for the effective divisor of the pulled-back ideal. With \(B_Y\) from
\eqref{eq:na-entropy}, put
\begin{equation}\label{eq:adjoint-input}
 U=L_{\A^1}-\Div(\mathfrak a)/k,\qquad
 D_Y=(b-c)U+cL_{\A^1}+B_Y .
\end{equation}
The pair \((X\times\A^1,X\times\{0\})\) is log smooth, hence
log canonical, so \(B_Y\ge0\). The sections \(\tau^{\ell_i}f_i\)
generate \(kU\) and span \(H^0(X,kL)\) over each \(\tau\ne0\).
Thus \(U\) is relatively semiample. The relative morphism over \(\A^1\)
defined by these sections lifts to the normalization \(\mathcal Z^U\)
of its image. This model inherits the marking and the relatively ample
pullback of \(\OO(1)/k\) under the finite normalization map.

\smallskip\noindent\emph{Marked Finite Generation.}
The divisor \(D_Y/b\) is the log discrepancy model of Darvas and Zhang
\cite[(11)]{dz} at level \(b\) for the class
\((1-c/b)U+(c/b)L_{\A^1}\). Such models need not be relatively semiample.
To see how the shift towards \(L_{\A^1}\) gives finite generation,
fix a canonical divisor \(K_X\) and use \(K_{\A^1}=\Div(d\tau)=0\) to write
\begin{equation}\label{eq:adjoint-positive}
 D_Y=K_Y+Y_{0,\red}+\Omega-Y_0,\qquad
 \Omega=(b-c)U+p_X^*(cL-K_X).
\end{equation}
Both summands of \(\Omega\) are relatively semiample. Since the base
is affine, a sufficiently divisible multiple \(q_\Omega\Omega\), with
\(q_\Omega>1\), is generated by finitely many global sections. Bertini's
theorem on \(Y\) and on each stratum of \(Y_{0,\red}\) gives a smooth
member \(D_\Omega\) of \(|q_\Omega\Omega|\) transverse to all strata.
Write \(Y_0=\sum_im_iE_i\), choose a rational \(0<\varepsilon_0<1/\max_im_i\)
and set
\begin{equation}\label{eq:boundary}
 \Gamma=\sum_i(1-\varepsilon_0m_i)E_i+q_\Omega^{-1}D_\Omega,\qquad
 K_Y+\Gamma\sim_{\mathbb Q}D_Y .
\end{equation}
Here \(Y_0=\Div(\tau)\) gives the equivalence. The boundary has simple
normal crossings and coefficients in \((0,1)\), so \((Y,\Gamma)\) is
Kawamata log terminal. On the generic fibre \(K_Y+\Gamma\sim_{\mathbb Q}bL\),
hence \(K_Y+\Gamma\) is big over \(\A^1\). Since \(Y\to\A^1\) is projective,
Birkar, Cascini, Hacon and McKernan \cite[Theorem~1.2(3)]{bchm} give finite
generation of \(\bigoplus_{l\ge0}H^0(Y,\lfloor l(K_Y+\Gamma)\rfloor)\)
over \(\C[\tau]\).

We now return to the original marking. The equivalence in
\eqref{eq:boundary} can change the powers of \(\tau\), so we use it only
to transfer finite generation. Choose \(q_1\in\ZZ_{>0}\) and
\(\mathfrak h\in\C(Y)^\times\) with
\(q_1D_Y=q_1(K_Y+\Gamma)+\Div(\mathfrak h)\) integral on both sides.
Multiplication by \(\mathfrak h^{-l}\) identifies the sections of
\(lq_1(K_Y+\Gamma)\) with those of \(lq_1D_Y\) compatibly with products.
Thus the latter form a finitely generated graded ring.
For a sufficiently divisible common multiple \(q\) of \(q_1\) and \(k\),
its \((q/q_1)\)-th Veronese is the complete marked ring
\begin{equation}\label{eq:marked-ring}
 \mathcal R=\bigoplus_{l\ge0}H^0(Y,lqD_Y)\ \subset\
 \bigoplus_{l\ge0}H^0(X,lqbL)\otimes\C[\tau,\tau^{-1}]
\end{equation}
generated in degree one over \(H^0(Y,\OO_Y)=\C[\tau]\). The inclusion
uses \(D_Y|_{\tau\ne0}=p_X^*(bL)\) under the original marking.

\smallskip\noindent\emph{Normality and the Actions.}
Give \(\varsigma\) degree one. A polynomial
\(\sum_l\mathfrak s_l\varsigma^l\in\C(Y)[\varsigma]\) lies in \(\mathcal R\)
exactly when \(\Div(\mathfrak s_l)+lqD_Y\ge0\) for every \(l\).
Thus \(\mathcal R\) is the intersection of this polynomial ring with
the valuation rings defined by the prime divisors \(E\subset Y\) via
\begin{equation}\label{eq:valuation}
 \sum_l\mathfrak s_l\varsigma^l\longmapsto
 \min_l\big(\ord_E\mathfrak s_l+lq\ord_ED_Y\big).
\end{equation}
All these rings are integrally closed, so \(\mathcal R\) is too. Define
\begin{equation}\label{eq:adjoint-model}
 \mathcal Z=\operatorname{Proj}_{\A^1}\mathcal R,\qquad
 \mathcal A=\OO_{\mathcal Z}(1)/(qb).
\end{equation}
Then \(\mathcal Z\) is normal and integral.
Its affine charts are flat over \(\A^1\) since they are torsion-free over \(\C[\tau]\). Moreover, \(\mathcal R[\tau^{-1}]\) is the product section ring.
The vertical divisor \(D_Y-bL_{\A^1}\) is invariant under the actions of \(G\) and \(\C^*\).
The linearization of \(qbL\) therefore makes
\(\OO_Y(qD_Y)=p_X^*\OO(qbL)\otimes\OO_Y(q(D_Y-bL_{\A^1}))\)
equivariant, independently of the Bertini member. Since \(\OO_{\mathcal Z}(1)\) is relatively very ample, the \emph{adjoint model} \((\mathcal Z,\mathcal A)\) with the product marking is a normal ample \(G\)-equivariant test configuration.

\smallskip\noindent\emph{The Fixed Divisor.}
Choose a smooth common resolution \(\pi_Y\colon W\to Y\),
\(\pi_{\mathcal Z}\colon W\to\mathcal Z\), unchanged over \(\tau\ne0\),
such that the central fibre has simple normal crossing support and the
full base ideal of \(\mathcal R_1\) pulls back to \(\OO_W(-\Xi)\).
Thus \(\Xi\ge0\) is the fixed divisor of the degree-one sections.
Keeping the notation for pullbacks, we have
\begin{equation}\label{eq:fixed-data}
 A=\pi_{\mathcal Z}^*\mathcal A,\quad D_W=(b-c)U+cL_{\A^1}+B_W,\quad
 \pi_{\mathcal Z}^*\OO_{\mathcal Z}(1)=\OO_W(q\pi_Y^*D_Y-\Xi).
\end{equation}
The fixed part of \(D_W\) itself also includes the change in log discrepancy from \(Y\) to \(W\).
We claim
\begin{equation}\label{eq:p5-fixed}
 \Phi_W=D_W-bA\ge0,\qquad \Phi_W\cdot A^n=0,\qquad A-U\ge0 .
\end{equation}
All differences here are marked vertical divisors. First,
\begin{equation*}
 D_W-\pi_Y^*D_Y=B_W-\pi_Y^*B_Y=K_{W/Y}+W_{0,\red}-\pi_Y^*Y_{0,\red}
\end{equation*}
is effective and \(\pi_Y\)-exceptional since \((Y,Y_{0,\red})\) is log
smooth. By normality of \(Y\) it adds no sections, so
\(H^0(W,lD_W)=H^0(Y,lD_Y)\) for divisible \(l\). By \eqref{eq:fixed-data},
\(\Phi_W=\Xi/q+(B_W-\pi_Y^*B_Y)\ge0\). Products of degree-one sections
span every degree of \(\mathcal R\), and each factor vanishes on \(\Xi\).
Thus for all sufficiently divisible \(l\),
\begin{equation}\label{eq:p5-nosections}
 H^0(W,lbA+l\Phi_W)=H^0(W,lbA)
\end{equation}
inside the same space of rational sections.

We show that \(\Phi_W\) is \(\pi_{\mathcal Z}\)-exceptional. Otherwise
some component dominates a divisor on \(\mathcal Z\). Since \(\mathcal Z\) is normal, \(\pi_{\mathcal Z}\) is an isomorphism at the generic point of that divisor. For fixed
divisible \(l_0>0\), the sheaf \(\pi_{\mathcal Z*}\OO_W(l_0\Phi_W)\)
therefore strictly contains \(\OO_{\mathcal Z}\) there. For large
divisible \(l\), twisting by \(\OO_{\mathcal Z}(lb\mathcal A)\) gives
a globally generated sheaf over the affine base. The projection formula
then gives a section of \(lbA+l_0\Phi_W\) outside
\(H^0(W,lbA)=H^0(\mathcal Z,lb\mathcal A)\), contradicting
\eqref{eq:p5-nosections} for \(l\ge l_0\). Exceptionality gives
\(\Phi_W\cdot A^n=0\) by the projection formula.

To compare \(A\) with \(U\), observe that
\begin{equation*}
 D_W-bU=c(L_{\A^1}-U)+B_W\ge0,
\end{equation*}
by \eqref{eq:adjoint-input} and log canonicity. For divisible \(l\),
multiply the sections of the base-point-free divisor \(lbU\) by the
canonical section of \(l(D_W-bU)\). The resulting subsystem of
\(|lD_W|\) has fixed divisor \(l(D_W-bU)\). The full system has fixed
divisor \(l\Phi_W\) by \eqref{eq:p5-nosections}, since \(lbA\) is base
point free. Hence \(l\Phi_W\le l(D_W-bU)\), or \(A\ge U\).

\smallskip\noindent\emph{The Logarithmic Intersection Identity.}
On the compactification by the product at infinity, \eqref{eq:na-energies}--\eqref{eq:s2-na}
\cite[Definition~7.13, (7.8)]{bhj} and the linearity of \(\fJ_\eta^{\NA}\) in \(\eta\) give
\begin{equation*}
 \fM^{\NA}(\LL)+\fJ_\theta^{\NA}(\LL)
 =V^{-1}B_W\cdot\LL^n+c\fJ_\omega^{\NA}(\LL),
 \qquad \LL=U,A .
\end{equation*}
Here \(\fJ_\omega^{\NA}(\LL)=V^{-1}L_{\A^1}\cdot\LL^n-n\fE^{\NA}(\LL)\).
For \(\LL=A\), substituting \(B_W+cL_{\A^1}=bA+\Phi_W-(b-c)U\)
and using \(\Phi_W\cdot A^n=0\) and
\(A^{n+1}=(n+1)V\fE^{\NA}(A)\) gives
\begin{equation}\label{eq:p5-log}
\begin{aligned}
 \fM^{\NA}(A)+\fJ_\theta^{\NA}(A)
 &=V^{-1}B_W\cdot A^n+c\fJ_\omega^{\NA}(A)
 =b\fE^{\NA}(A)-(b-c)\fE^{\NA}(U)-(b-c)\mathfrak r,\\
 \mathfrak r&=\fE^{\NA}(A)-\fE^{\NA}(U)-V^{-1}(A-U)\cdot A^n\ \ge0 .
\end{aligned}
\end{equation}
Concavity of \(\fE^{\NA}\) along \(U_\vartheta=U+\vartheta(A-U)\), \(0\le\vartheta\le1\),
gives the sign of \(\mathfrak r\). Indeed, \(\fE^{\NA}(U_\vartheta)\)
has derivative \(V^{-1}(A-U)\cdot U_\vartheta^n\), so \(\mathfrak r\)
measures how far the tangent at \(1\) lies above the graph at \(0\).
The second derivative is \(nV^{-1}(A-U)^2\cdot U_\vartheta^{n-1}\).
Write \(A-U=\sum_Ee_EE\)
and \(W_0=\sum_Em_EE\). For a product \(\Pi\) of \(n-1\) relatively nef
classes and each central component \(E\), \(W_0\cdot E\cdot\Pi=0\)
since \(W_0\) is linearly equivalent to the fibre at infinity.
Eliminating diagonal terms gives
\begin{equation*}
 (A-U)^2\cdot\Pi
  =-\sum_{\{E,E'\}}m_Em_{E'}\Big(\frac{e_E}{m_E}-\frac{e_{E'}}{m_{E'}}\Big)^2
 (E\cdot E'\cdot\Pi)\le0,
\end{equation*}
where the sum runs over unordered pairs of distinct components. Each
\(E\cdot E'\) is an effective vertical cycle, so its intersection with
\(\Pi\) is nonnegative (for \(n=1\) the product is empty). Taking
\(\Pi=U_\vartheta^{n-1}\), which is allowed by relative nefness of \(U\)
and \(A\), proves concavity and hence \eqref{eq:p5-log}.

\subsection{The Fixed Flag Lemma}\label{sec:p5-estimates}
Choose a finite family of \(\C^*\)-homogeneous generators \(\tau^{\ell^A_j}f^A_j\) of \(\mathcal R_1=H^0(Y,qD_Y)\)
over \(\C[\tau]\), with \(\ell^A_j\in\ZZ\) and \(f^A_j\in H^0(X,qbL)\). Set
\begin{equation}\label{eq:adjoint-potential}
 p_s=(qb)^{-1}\log\sum_j e^{-s\ell^A_j}|f^A_j|^2_{qb\phi_0} .
\end{equation}
Localizing at \(\tau\) shows that the \(f^A_j\) span \(H^0(X,qbL)\). Since \(qbL\) and \(kL\) are very ample, \(p_s\) and \(v_s\) are smooth Kähler potentials.

For \(v\in\mathcal H_\omega\), the quantized entropy of Darvas and Zhang \cite[(4)]{dz} is
\begin{equation}\label{eq:quantized-entropy}
 \sup_{p'\in\mathcal H_\omega}\Big\{b\big(\fE(p')-\fE(v)\big)-\log\int_X e^{b(p'-v)}\,d\nu\Big\}.
\end{equation}
For the pair \(v_s,p_s\) we modify \eqref{eq:quantized-entropy} by
giving \(v_s\) the coefficient \(b-c\) dictated by \(D_Y\). We estimate
the exponential integral and the functional terms separately. Put
\begin{gather}
 Q_s=\int_X\exp\big(bp_s-(b-c)v_s\big)\,d\nu,
 \label{eq:integral}\\
 \mathcal B_s=b\fE(p_s)-(b-c)\fE(v_s)-\fJ_\theta(p_s).
 \label{eq:comparison}
\end{gather}

\Needspace{4\baselineskip}
\begin{lemma}[Fixed Flag Lemma]\label{lem:finite-adjoint-witness}
For each \(G\)-invariant flag, the marked adjoint model of \cref{sec:p5-model}
is normal, ample and \(G\)-equivariant. The generators in
\eqref{eq:adjoint-potential} can be chosen so that \(p_s\ge v_s\)
for all \(s\ge0\). With this marking, \(\fJ^{\NA}(A)=-\fE^{\NA}(A)\), and
\begin{gather*}
 \lim_{s\to\infty}\frac{\mathcal B_s}s
   =\fM^{\NA}(A)+(b-c)\mathfrak r\ge\fM^{\NA}(A),\\
 \limsup_{s\to\infty}\frac{\log Q_s}s\le0,\qquad
 \limsup_{s\to\infty}\frac{\hat\fJ_T(p_s)}s\le\fJ_T^{\NA}(A).
\end{gather*}
\end{lemma}

\begin{proof}
The algebraic assertion follows from \cref{sec:p5-model}. To arrange
\(p_s\ge v_s\), take products of \(M=qb/k\) generators
\(\hat f_i=\tau^{\ell_i}f_i\) of \(kU\). These are sections of \(qbU\)
since \(k\mid q\). By \eqref{eq:adjoint-input},
\(D_Y-bU=c(L_{\A^1}-U)+B_Y\ge0\). Multiplication by the canonical section of \(q(D_Y-bU)\) embeds \(H^0(Y,qbU)\) in \(\mathcal R_1\). Since this section equals \(1\) off the central fibre under \eqref{eq:marked-ring}, the embedding preserves the powers of \(\tau\).

Include one product for each ordered tuple \((i_1,\ldots,i_M)\) among
the generators in \eqref{eq:adjoint-potential}, retaining repetitions.
At \(|\tau|^2=e^{-s}\), \eqref{eq:flag-potential} gives
\begin{equation*}
 e^{qb p_s}\ge
 \sum_{i_1,\ldots,i_M}|\hat f_{i_1}\cdots\hat f_{i_M}|^2_{qb\phi_0}
 =\Big(\sum_i|\hat f_i|^2_{k\phi_0}\Big)^M=e^{qb v_s}.
\end{equation*}
Thus \(p_s\ge v_s\) for all \(s\ge0\).

Since \(W\) principalizes the full base ideal of \(\mathcal R_1\),
dividing the pulled-back generators by a local equation of \(\Xi\)
gives generators of \(qbA\) with no common zero \eqref{eq:fixed-data}.
The \(\hat f_i\) generate \(kU\). In smooth metrics both sums of squared
norms are bounded above and away from zero by compactness over the
closed unit disc. For local equations \(x_E\) of the components \(E\),
pullback by the marking sends a frame of \(qbA\) to a product frame times
\(\prod_E x_E^{qb\,\ord_E(L_{\A^1}-A)}\) up to a unit, and similarly for \(kU\).
Taking normalized logarithms gives
\begin{equation}\label{eq:p5-local}
  v_s=\sum_E\ord_E(L_{\A^1}-U)\log|x_E|^2+O(1),\qquad
 p_s=\sum_E\ord_E(L_{\A^1}-A)\log|x_E|^2+O(1).
\end{equation}
For two choices of generators, \eqref{eq:integral} gives
\(\big|\log Q'_s-\log Q_s\big|\le b\|p'_s-p_s\|_\infty=O(1)\)
uniformly in \(s\), with a bound depending on the families.

\smallskip\noindent\emph{The Slopes and Their Normalization.}
For bounded potentials \(u\le u'\), integration by parts gives
\begin{equation}\label{eq:p5-chi-monotone}
 \fJ_\theta(u')-\fJ_\theta(u)+\bar\theta\big(\fE(u')-\fE(u)\big)
 =\frac1{V_\omega}\sum_{i=0}^{n-1}\int_X(u'-u)\,\theta\wedge\omega_{u'}^i\wedge\omega_u^{n-1-i}
 \ge0,
\end{equation}
by \eqref{eq:theta}. Comparing \(u\) with \(u'\pm\|u-u'\|_\infty\) shows that \(\fJ_\theta\) and \(\fE\) are Lipschitz for the uniform
norm with constants \(2\bar\theta\) and \(1\), respectively. On the
polarizations of \(\mathcal Z\) and \(\mathcal Z^U\) over the closed unit
disc, choose smooth \(S^1\)-invariant positive metrics, adding a strictly
subharmonic weight in \(\tau\) if needed. Their weights differ by
bounded functions from the continuous Fubini--Study weights on the same
models. Thus, after transport by the marking, replacing \(v_s\) and \(p_s\) by these smooth families changes \(\fE\) and \(\fJ_\theta\) only by \(O(1)\). By \cref{sec:s2-tc},
\begin{equation}\label{eq:p5-slopes}
 \frac{\fE(v_s)}s\to\fE^{\NA}(U),\qquad
 \frac{\fE(p_s)}s\to\fE^{\NA}(A),\qquad
 \frac{\fJ_\theta(p_s)}s\to\fJ_\theta^{\NA}(A).
\end{equation}
Substituting \eqref{eq:p5-slopes} into \eqref{eq:comparison} and using
\eqref{eq:p5-log} gives the stated limit of \(\mathcal B_s/s\).

\smallskip\noindent\emph{An Integral Controlled by the Fixed Divisor.}
We use \(\Phi_W\ge0\) to show that
\begin{equation}\label{eq:p5-integral}
 \limsup_{s\to\infty}\frac{\log Q_s}s\le0 .
\end{equation}
For \(\varepsilon_1>0\), integration in polar coordinates, with \(|\tau|^2=e^{-s}\), gives
\begin{equation*}
 \int_{X\times\{0<|\tau|<1\}}e^{bp_s-(b-c)v_s}\,|\tau|^{-2(1-\varepsilon_1)}\,
 d\nu\wedge d\mathrm{area}(\tau)
 =\pi\int_0^\infty e^{-\varepsilon_1 s}Q_s\,ds .
\end{equation*}
By \eqref{eq:p5-local}, the orders of the exponential factor along the central components are those of
\(b(L_{\A^1}-A)-(b-c)(L_{\A^1}-U)=\Phi_W-B_W\)
(see \eqref{eq:fixed-data} and \eqref{eq:p5-fixed}).
Write \(\kappa_E=\ord_E K_{W/(X\times\A^1)}\) for the Jacobian order
and \(m_E=\ord_E\tau\). Since \(\ord_E B_W=\kappa_E+1-m_E\) by \eqref{eq:na-entropy},
the pullback density is a bounded factor times a product of powers of
\(|x_E|^2\) with exponents
\begin{equation*}
 \kappa_E+\ord_E\Phi_W-(\kappa_E+1-m_E)-(1-\varepsilon_1)m_E
 =-1+\ord_E\Phi_W+\varepsilon_1m_E>-1 .
\end{equation*}
Simple normal crossings give local integrability, and properness over
the closed unit disc gives finiteness of the integral. To pass from
this integral to a pointwise estimate, note that the \(s\)-derivatives
in \eqref{eq:flag-potential} and \eqref{eq:adjoint-potential} are weighted
averages of the finitely many numbers \(-\ell_i/k\) and \(-\ell^A_j/(qb)\),
respectively. Thus \(|\partial_s\log Q_s|\le L_F\) for a constant \(L_F\) determined by this fixed family, and
\begin{equation*}
 e^{-\varepsilon_1s}Q_s
 \le e^{L_F+\varepsilon_1}\int_s^{s+1}e^{-\varepsilon_1s'}Q_{s'}\,ds'\longrightarrow0 .
\end{equation*}
Hence \(\limsup_{s\to\infty}s^{-1}\log Q_s\le\varepsilon_1\) for every
\(\varepsilon_1>0\), proving \eqref{eq:p5-integral}.
For \(\ell_i=0\), the bounds \(p_s\ge v_s\) and \(b>c>0\) give
\begin{equation*}
 Q_s\ge\int_Xe^{cp_s}\,d\nu\ge\int_X|f_i|_{k\phi_0}^{2c/k}\,d\nu>0.
\end{equation*}
Thus \(\log Q_s/s\to0\). Jensen's inequality and \eqref{eq:sup-comparison} give
\(\sup_Xp_s\le C_0+c^{-1}\log Q_s\), while the same section bounds
\(\sup_Xp_s\) from below independently of \(s\). Hence \(\sup_Xp_s/s\to0\).

\smallskip\noindent\emph{The Ordinary and Reduced \(J\)-Norms.}
By \eqref{eq:s2-sup} and \eqref{eq:p5-slopes},
\(\hat\fJ(p_s)/s\to-\fE^{\NA}(A)\). Take a smooth positive
\(S^1\)- and \(T_c\)-invariant metric on \(\mathcal A\) over the closed unit disc. Its potentials satisfy \(\varphi_s=p_s+O(1)\), so
\(\hat\fJ(p_s)=\fJ(\varphi_s)+O(1)\) by \eqref{eq:sup-comparison}
and the Lipschitz bound in \cref{sec:s2-functionals}. Thus
\(\fJ^{\NA}(A)=-\fE^{\NA}(A)\) by the slope formula
\cite[Theorem~3.6]{bhj2}.

We show that
\begin{equation}\label{eq:p5-ST}
 \limsup_{s\to\infty}\frac{\hat\fJ_T(p_s)}s\le\fJ_T^{\NA}(A).
\end{equation}
By the same Lipschitz bound for \(\hat\fJ_T\), it suffices to bound
\(\limsup_s\hat\fJ_T(\varphi_s)/s\) by \(\fJ^{\NA}((\mathcal Z,\mathcal A)_\xi)\) for every
\(\xi\in N_{\mathbb R}(T)\). For an integral \(\xi\), the same metric
gives the family \(P_{\xi(\tau)}\varphi_s\), \(|\tau|^2=e^{-s}\), of the
twisted configuration \((\mathcal Z,\mathcal A)_\xi\), so
\(\hat\fJ_T(\varphi_s)\le \hat\fJ(P_{\xi(\tau)}\varphi_s)\le\fJ(P_{\xi(\tau)}\varphi_s)+C_0\),
and the slope formula \cite[Theorem~3.6]{bhj2} gives the bound. For
\(\xi=\xi'/d'\) with \(\xi'\) integral and \(d'\ge1\) an integer, apply this
to the normalized base change of \(\mathcal Z\) of degree \(d'\).
Its family at parameter \(s\) is \(\varphi_{d's}\) up to a bounded function.
By \eqref{eq:s2-base-change},
\(d'\limsup_s\hat\fJ_T(\varphi_s)/s\le d'\,\fJ^{\NA}((\mathcal Z,\mathcal A)_\xi)\). The case of real \(\xi\) follows from the Lipschitz continuity in \cref{sec:s2-rays}.
\end{proof}

\subsection{Comparison with a Single Potential}\label{sec:p5-comparison}
We now fix \(s\) and add a common constant \(h\) to \(v_s\) and \(p_s\), so that both can be compared with \(u\) pointwise. The quantities \(\mathcal B_s\) and \(Q_s\) still
refer to the original pair \(v_s,p_s\).

\Needspace{4\baselineskip}
\begin{proposition}\label{prop:finite-comparison}
Let \(u\) be a bounded \(\omega\)-psh potential of finite entropy
with \(\fE(u)=0\). Suppose that, for some \(s\ge0\) and \(h\in\mathbb R\),
\begin{equation}\label{eq:gaps}
 u\le z=v_s+h\le p=p_s+h,\qquad g=\fE(z),\qquad g'=\fE(p).
\end{equation}
Then the two gaps give the bound
\begin{equation*}
 \mathcal B_s\le\fM(u)+\bar\theta g'+n(b-c)g+\log Q_s .
\end{equation*}
\end{proposition}

\begin{proof}
For bounded \(u_0\le u_1\), the mixed Monge--Ampère energy formula
\begin{equation}\label{eq:energy-gap}
 \fE(u_1)-\fE(u_0)=\frac1{(n+1)V_\omega}\sum_{i=0}^n\int_X(u_1-u_0)\,
 \omega_{u_1}^i\wedge\omega_{u_0}^{n-i}
\end{equation}
has nonnegative terms decreasing in \(i\) by integration by parts.
In particular \(0\le g\le g'\). For \(u\le z\), keeping only the first
term gives \(\int_X(z-u)\,d\nu_u\le(n+1)g\). For \(u\le p\), bounding
the average by the first term gives \(g'\le\int_X(p-u)\,d\nu_u\).
Together these estimates bound the integral of the exponent from below.
Apply entropy duality
\(\int_X f\,d\nu_u\le\fH(u)+\log\int_Xe^f\,d\nu\) to
\begin{equation}\label{eq:dual-weight}
 f=bp_s-(b-c)v_s=b(p-u)-(b-c)(z-u)+cu-ch,\qquad
 \int_Xe^f\,d\nu=Q_s .
\end{equation}
This is the same use of Jensen's inequality as in Darvas and Zhang's
bound for the quantized entropy \cite{dz}. Since
\(-\int_Xu\,d\nu_u=\fJ_\omega(u)\) by normalization, the two bounds give
\begin{equation}\label{eq:p5-jensen}
 bg'\le\fH(u)+c\fJ_\omega(u)+ch+\log Q_s+(n+1)(b-c)g .
\end{equation}
Returning to the original pair cancels \(ch\). Indeed,
\(\fE(p_s)=g'-h\) and \(\fE(v_s)=g-h\), so subtracting
\((b-c)g+ch\) from \eqref{eq:p5-jensen} gives
\begin{equation}\label{eq:pair-upper}
 b\fE(p_s)-(b-c)\fE(v_s)
 \le \fH(u)+c\fJ_\omega(u)+n(b-c)g+\log Q_s .
\end{equation}
Finally, positivity of \(\theta\) gives
\(\fJ_\theta(p_s)=\fJ_\theta(p)\ge\fJ_\theta(u)-\bar\theta g'\)
by \eqref{eq:p5-chi-monotone}. Subtracting this bound from
\eqref{eq:pair-upper} cancels \(c\fJ_\omega(u)\), leaving
\(\fH(u)-\fJ_\rho(u)=\fM(u)\) and the stated errors.
\end{proof}

\section{From a Geodesic Segment to a Flag}\label{sec:segment}
Throughout this section, let \(y\in\mathcal H_\omega\) be \(K\)-invariant,
with \(\fE(y)=0\), \(R=\sup_X y\ge1\) and \(\fM(y)\le0\).
Let \(\gamma_s\) be the point at parameter \(s/R\) on Chen's weak geodesic
segment in \(\mathcal E^1\) from \(0\) to \(y\). Then
\(\hat\fJ(\gamma_s)=\sup_X\gamma_s=s\) (\cref{lem:sign-segment-bounds}).
Rays of test configurations, parametrized by \(s=-\log|\tau|^2\), are compared with \(\gamma_s\) at the same value of \(s\).

For \(s_k\le s\le R\), we want a shifted flag potential that lies above
\(\gamma_s\) pointwise and in the closed \(d_1\)-ball of radius \(C_2s/k\)
centred at \(\gamma_s\) (see \eqref{eq:threshold}). Once we have the
pointwise bound, the \(d_1\)-distance equals the Monge--Ampère energy
gap by \eqref{eq:s2-d1}. We prove the two bounds separately, then round
the eigenvalues and show that both bounds persist for nearby flags at
the same \(s\) (\cref{lem:nearby-flag}).

\subsection{Linear Growth Along the Segment}\label{sec:seg-segment}\label{sec:seg-energies}
Selecting a test configuration relies on the linear growth of the reduced supremum along a finite
segment. The same argument also proves the ray identity in
\cref{sec:intro}.

\Needspace{4\baselineskip}
\begin{lemma}\label{lem:sign-segment-bounds}
For \(0\le s\le R\), we have
\begin{gather}
 \fE(\gamma_s)=0,\qquad \sup_X\gamma_s=s,\qquad
 \hat\fJ_T(\gamma_s)=\frac sR\,\hat\fJ_T(y),\label{eq:p3-ST}\\
 \fM(\gamma_s)\le\frac sR\,\fM(y),\qquad
 \fH(\gamma_s)+c\fJ_\omega(\gamma_s)\le\bar\theta s .\label{eq:seg-segment}
\end{gather}
\end{lemma}

\begin{proof}
The claims for \(\fE\) and \(\fM\) follow from affineness and
convexity along geodesics, respectively (\cref{sec:s2-functionals}),
since both functionals vanish at \(0\).

\smallskip\noindent\emph{The Supremum.}
Along the weak geodesic \(u_\vartheta\) from \(0\) to any \(u_1\in\mathcal H_\omega\),
the supremum is affine by \cite[Proposition~1.10]{bbj} since
\(u_1\) is bounded above. As \(\fE\) is also affine,
\begin{equation}\label{eq:p3-S-linear}
  \sup_Xu_\vartheta=\vartheta\sup_Xu_1,\qquad
 \hat\fJ(u_\vartheta)=\vartheta\hat\fJ(u_1)\qquad(0\le\vartheta\le1).
\end{equation}
Taking \(u_1=y\) and \(\vartheta=s/R\) gives \(\sup_X\gamma_s=s\).
The subgeodesic \(w_\vartheta=\vartheta\inf_X y\) bounds \(\gamma_s\)
from below, so \(\|\gamma_s\|_\infty\to0\) as \(s\downarrow0\).

\smallskip\noindent\emph{Twisting the Segment.}
Li compares \(\fJ\) along twisted segments up to a bounded error
\cite[proof of Proposition~6.2]{li}. For \(\hat\fJ\), the comparison is exact.

On the strip \(\Sigma=\{\zeta\in\C:0\le\Re\zeta\le1\}\), write \(\vartheta=\Re\zeta\)
and let \(p_X\) denote projection to \(X\). The weak geodesic between bounded
\(\omega\)-psh endpoints \(u_0,u_1\) is the upper envelope of subgeodesics
\(w(x,\zeta)=w_\vartheta(x)\) \cite[Theorem~1.7]{bbj}. Here \(\phi_0+w\) is plurisubharmonic in local frames on the interior, and the boundary upper limits of \(w\) on \(\Re\zeta=j\) are at most \(u_j\) for \(j=0,1\). Since \(K\) fixes the endpoints, \(\gamma_s\) is \(K\)-invariant.

The pullback \(P_\sigma\) in \eqref{eq:lift} preserves order for all \(\sigma\in G\).
On \(T\) we have \(P_\sigma P_{\sigma'}=P_{\sigma\sigma'}\), and on \(K\)
we have \(P_\sigma u=u\circ\sigma\) by \(K\)-invariance of \(\phi_0\).
For any \(\xi\in\NR\), put
\begin{equation}\label{eq:strip-twist}
 \sigma_\xi(\zeta)=\exp(-\zeta\xi/2),\qquad y_\xi=P_{\sigma_\xi(1)}y .
\end{equation}
The holomorphic strip map \((x,\zeta)\mapsto(\sigma_\xi(\zeta)x,\zeta)\)
lifts to \(p_X^*(rL)\), so pulling back \(\phi_0+w\) preserves
plurisubharmonicity. For \(T_c\)-invariant \(w\) the pullback is
\(\phi_0+P_{\sigma_\xi(\vartheta)}w_\vartheta\), since
\(\sigma_\xi(i\mathbb R)\subset T_c\) even for irrational \(\xi\).
It therefore sends \(T_c\)-invariant subgeodesics from \(0\) to \(y\)
to such subgeodesics from \(0\) to \(y_\xi\), preserving the boundary
inequalities. The inverse is the strip map for \(-\xi\).
Both envelopes are \(T_c\)-invariant since \(T\) is abelian and \(T_c\)
fixes the endpoints. Thus the map takes one envelope to the other,
so \(P_{\sigma_\xi(\vartheta)}\gamma_{\vartheta R}\) is the geodesic from
\(0\) to \(y_\xi\). By \eqref{eq:p3-S-linear},
\begin{equation}\label{eq:p3-twisted-S}
 \hat\fJ\bigl(P_{\sigma_\xi(\vartheta)}\gamma_{\vartheta R}\bigr)
 =\vartheta \hat\fJ\bigl(P_{\sigma_\xi(1)}y\bigr)\qquad(0\le\vartheta\le1).
\end{equation}

For \(0<\vartheta\le1\), both \(\sigma_\xi(\vartheta)\) and
\(\sigma_\xi(1)\) cover \(T/T_c\) as \(\xi\) ranges over \(\NR\).
Since \(T_c\) fixes the segment, taking infima in \eqref{eq:p3-twisted-S}
gives the last equality in \eqref{eq:p3-ST} by \eqref{eq:s2-sup}.
At \(\vartheta=0\) both sides vanish since \(\hat\fJ\ge0\) and \(\hat\fJ(0)=0\).

We now turn to the ray identity. Let \(u_s=u_s^{\XX}\) be the \(T_c\)-invariant weak geodesic ray of a \(T\)-equivariant test configuration. Since \(\hat\fJ\) ignores constants, we work with the ray before normalizing it. For \(\xi=\xi'/d\) with \(\xi'\) integral
and \(d\ge1\), the \(\xi'\)-twisted marking on
\(\XX_d\) gives \(P_{\sigma_{\xi'}(s')}u_{ds'}\), again geodesic by the strip
argument for bounded endpoints \cite[Theorem~1.7 and Proposition~1.10]{bbj}.
Since the pullback metric is locally bounded, this geodesic is the
twisted model's unique maximal ray from \(0\) \cite[Theorem~6.6 and Example~6.8]{bbj}.
At \(s'=s/d\), the unreduced identity in \cref{sec:intro} and \eqref{eq:s2-base-change} give
\[
 \hat\fJ(P_{\sigma_\xi(s)}u_s)
 =\frac{s}{d}\,\fJ^{\NA}((\XX_d,\LL_d)_{\xi'})
 =s\,\fJ^{\NA}((\XX,\LL)_\xi).
\]
Continuity in \(\xi\) follows from \cref{sec:s2-rays} and
\(\hat\fJ(P_\sigma u)=\sup_X(u-\phi_{\sigma^{-1}})-\fE(u)+\fE(\phi_{\sigma^{-1}})\)
by \eqref{eq:lift} and invariance of \(\fE\)-differences. Taking infima over real twists gives
\(\hat\fJ_T(u_s)=s\,\fJ_T^{\NA}(\XX,\LL)\), recovering Hisamoto's reduced slope
formula \cite[Theorem~B]{his} for these rays by \eqref{eq:sup-comparison}.

Finally, \(\fM(u)\le0\) for \(u=\gamma_s\) by convexity.
Chen's formula and \eqref{eq:p3-positive} yield the remaining bound in \eqref{eq:seg-segment}:
\begin{equation*}
 \fH(u)+c\fJ_\omega(u)=\fM(u)+\fJ_\theta(u)\le\bar\theta s .
\end{equation*}
In particular each point of the segment has finite entropy.
\end{proof}

For the estimates below we use the endpoint case \(s=R\) of \eqref{eq:seg-segment} with \(c=k_0\),
\begin{equation}\label{eq:seg-endpoint}
 \fH(y)+k_0\fJ_\omega(y)\le\bar\rho_{k_0}R .
\end{equation}

\subsection{Hilbert Norms and Bergman Kernel Estimates}\label{sec:seg-hilbert}\label{sec:seg-point}
Fix a multiple \(k>k_0\) of \(r\) with \(kL\) very ample and give
\(kL\) the induced linearization. To interpolate between the Hilbert
norms \eqref{eq:hilbert} at \(0\) and \(y\), put
\begin{equation}\label{eq:spectrum}
 N_k=\dim_{\mathbb C}H^0(X,kL),\qquad
 \Upsilon_y=R^{-1}\log\big(\Hilb_k(0)^{-1}\Hilb_k(y)\big).
\end{equation}
The operator \(\Upsilon_y\) is self-adjoint for \(\Hilb_k(0)\).
In an orthonormal eigenbasis \((f_i)\) with eigenvalues \(\mu_i\),
we have \(\Hilb_k(y)(f_i,f_j)=\delta_{ij}e^{R\mu_i}\).
Write \(\Hilb_k(0)e^{s\Upsilon_y}\) for the Hermitian form
\((f,f')\mapsto\Hilb_k(0)(e^{s\Upsilon_y}f,f')\). We order forms by
their values on the diagonal.

For a positive Hermitian form \(H\) and an \(H\)-orthonormal basis \((f'_i)\),
the Fubini--Study potential and the Bergman kernel are given by
\begin{equation}\label{eq:bergman}
 \FS(H)=k^{-1}\log\sum_i|f'_i|^2_{k\phi_0},\qquad
 e^{k\FS(H)(x)}=\sup_{f\ne0}\frac{|f(x)|^2_{k\phi_0}}{H(f,f)}.
\end{equation}
Thus \(\FS\) reverses order. The interpolating form has orthonormal
basis \((e^{-s\mu_i/2}f_i)\), so \eqref{eq:bergman} gives the second
equality in
\begin{equation}\label{eq:p4-logsum}
 \FS_s\mathrel{:=}\FS\big(\Hilb_k(0)e^{s\Upsilon_y}\big),\qquad
 e^{k\FS_s}=\sum_ie^{-s\mu_i}|f_i|^2_{k\phi_0} .
\end{equation}
Since \(kL\) is base point free, \(\FS_0\) is continuous. Both
\(\|\FS_0\|_\infty\) and \(\|e^{k\FS_0}\|_\infty\) depend only on \(k\)
and the standing data (\S\ref{sec:standing-data}).

\smallskip\noindent\emph{The Lower Spectral Bound.}
By \eqref{eq:hilbert}, \(y\le R\) gives
\(e^{R\mu_i}\ge e^{-(k-k_0)R}\), hence \(\mu_i\ge-(k-k_0)\).

\smallskip\noindent\emph{Adjoint Weights.}
Set \(L'=kL-K_X\) and view \(f\) as a section of \(K_X+L'=kL\).
In local coordinates \(d\nu=e^{-\phi_\nu}d\mathrm{Leb}\), so
\(\dd\phi_\nu=\rho\). For bounded \(\omega\)-psh \(u\), give \(L'\) the weight
\begin{equation}\label{eq:adjoint-weight}
 \phi'_u=k\phi_0+\phi_\nu+(k-k_0)u,\qquad
 \int_X|f|^2e^{-\phi'_u}=\Hilb_k(u)(f,f).
\end{equation}
Thus \(\Hilb_k(u)\) is the adjoint \(L^2\) inner product in
\cite[Proposition~3.1]{ber}, and
\begin{equation*}
  \dd\phi'_u=(k-k_0)\omega_u+k_0\omega+\rho\ge c_{\mathrm B}\omega .
\end{equation*}

\smallskip\noindent\emph{Comparison Along the Strip.}
On \(0\le\Re\zeta\le R\), set \(\gamma(x,\zeta)=\gamma_{\Re\zeta}(x)\).
Since \(\gamma\) is a \(C^{1,1}\) weak geodesic (\cref{sec:s2-functionals}),
the adjoint weight \eqref{eq:adjoint-weight} satisfies
\begin{equation*}
  \dd\phi'_\gamma=(k-k_0)\bigl(p_X^*\omega+\dd\gamma\bigr)
  +p_X^*(k_0\omega+\rho)\ge c_{\mathrm B}p_X^*\omega .
\end{equation*}
Thus \(\phi'_\gamma\) is a \(C^{1,1}\) subgeodesic of weights on \(L'\)
with endpoint forms \(\Hilb_k(0)\) and \(\Hilb_k(y)\).
After we rescale the strip to unit width, Berndtsson's comparison \cite[Proposition~3.1 and the paragraph following its proof]{ber} gives the first inequality below, and the second follows because \(\FS\) reverses order:
\begin{equation}\label{eq:p4-matrix}
 \Hilb_k(0)e^{s\Upsilon_y}\le\Hilb_k(\gamma_s),\qquad
  \FS\big(\Hilb_k(\gamma_s)\big)\le\FS_s
 \qquad(0\le s\le R).
\end{equation}

\smallskip\noindent\emph{The Upper Spectral Bound.}
We obtain a bound independent of \(y\) by looking near the initial
endpoint. For \(0<s\le R\), put \(u=\gamma_s\) and \(k'=k-k_0\).
Apply \eqref{eq:p4-matrix} to \(f_i\) and subtract
\(1=\int_X|f_i|^2_{k\phi_0}\,d\nu\). Pointwise,
\(e^{-k'u}-1\le k'u^-e^{k'\|u\|_\infty}\), with \(u^-=\max\{-u,0\}\), and
\(|f_i|^2_{k\phi_0}\le e^{k\FS_0}\) by \eqref{eq:p4-logsum}, so
\begin{equation*}
 s\mu_i\le e^{s\mu_i}-1\le\int_X|f_i|^2_{k\phi_0}\bigl(e^{-k'u}-1\bigr)\,d\nu
 \le k'e^{k'\|u\|_\infty}\|e^{k\FS_0}\|_\infty\int_Xu^-\,d\nu .
\end{equation*}
As \(\int_Xu\,d\nu=\fJ(u)\ge0\), the integral of \(u^-\) is at most
\(\int_Xu^+\,d\nu\le\sup_Xu=s\), by \eqref{eq:p3-ST}. Dividing by
\(s\) and letting \(s\downarrow0\), with \(\|\gamma_s\|_\infty\to0\), we obtain
the upper bound in
\begin{equation}\label{eq:p4-spectral}
 -(k-k_0)\le\mu_i\le(k-k_0)\,\|e^{k\FS_0}\|_\infty .
\end{equation}

\smallskip\noindent\emph{The Pointwise Lower Bound.}
For bounded \(\omega\)-psh \(u\), the curvature bound after \eqref{eq:adjoint-weight}
lets us apply Berndtsson's estimate \cite[Lemma~4.1]{ber}. The adjoint Bergman
kernel is at least \(\delta_{\mathrm B}e^{\phi'_u}\omega^n/n!\).
Since \(|f|^2e^{-\phi'_u}=|f|^2_{k\phi_0}e^{-(k-k_0)u}\,d\nu\)
and \(d\nu=\omega^n/V_\omega\), we obtain at each \(x\in X\)
\begin{equation}\label{eq:p4-point}
  k\FS\big(\Hilb_k(u)\big)(x)\ge(k-k_0)u(x)-\log\ce,
\end{equation}
where \(\ce\) depends only on \((X,\omega)\) by \eqref{eq:extension-constants}.
For \(u=\gamma_s\), we combine \eqref{eq:p4-point} with the second
inequality in \eqref{eq:p4-matrix} and use \(\sup_X\gamma_s=s\) to obtain
\begin{equation}\label{eq:p4-below}
 \FS_s\ge \frac{k-k_0}{k}\gamma_s-\frac{\log\ce}{k}
 \ge \gamma_s-\frac{k_0s+\log\ce}{k}\qquad(0<s\le R).
\end{equation}

\subsection{Monge--Ampère Energy of the Fubini--Study Potential}\label{sec:seg-energy}
The endpoint entropy estimate \eqref{eq:seg-endpoint} controls
\(\fE(\FS_R)\). Indeed, taking the trace in the \(\Hilb_k(y)\)-orthonormal
basis \((e^{-R\mu_i/2}f_i)\) gives
\begin{equation*}
 \int_Xe^{k\FS_R-(k-k_0)y}\,d\nu=\sum_ie^{-R\mu_i}\,\Hilb_k(y)(f_i,f_i)=N_k .
\end{equation*}
Entropy duality and concavity of \(\fE\) give
\begin{equation*}
 \int_X f\,d\nu_y\le\fH(y)+\log\int_Xe^f\,d\nu,\qquad
 \fE(\FS_R)-\fE(y)\le\int_X(\FS_R-y)\,d\nu_y .
\end{equation*}
Take \(f=k\FS_R-(k-k_0)y\). Since \(\fE(y)=0\) and
\(-\int_Xy\,d\nu_y=\fJ_\omega(y)\), we obtain
\begin{equation}\label{eq:p4-end}
 k\fE(\FS_R)\le\fH(y)+k_0\fJ_\omega(y)+\log N_k
 \le \bar\rho_{k_0}R+\log N_k .
\end{equation}

To interpolate, set \(\widetilde\FS(x,\zeta)=\FS_{\Re\zeta}(x)\) on
\(X\times\C\). In a local frame, \(\phi_0+\widetilde\FS\) is \(k^{-1}\)
times the logarithm of the sum of squared moduli of the holomorphic
functions \(e^{-\zeta\mu_i/2}f_i\). Since these functions have no common zero, \(\widetilde\FS\) is a smooth subgeodesic with
\(\omega_{\widetilde\FS}=p_X^*\omega+\dd\widetilde\FS\ge0\).
Applying \(\dd\) to the integrand in \eqref{eq:monge-ampere} gives a
telescoping sum,
\begin{equation*}
  \dd\Bigl(\widetilde\FS\sum_{j=0}^n\omega_{\widetilde\FS}^j\wedge(p_X^*\omega)^{n-j}\Bigr)
 =\omega_{\widetilde\FS}^{n+1}-(p_X^*\omega)^{n+1}=\omega_{\widetilde\FS}^{n+1}\ge0,
\end{equation*}
so integrating over \(X\) yields a subharmonic function of \(\zeta\). Since this function depends only on \(s=\Re\zeta\), \(\fE(\FS_s)\) is convex in \(s\).
Using \(|\fE(\FS_0)|\le\|\FS_0\|_\infty\), \(\log N_k\ge0\) and
\eqref{eq:p4-end}, we get, for \(0\le s\le R\),
\begin{equation}\label{eq:p4-energy}
 \fE(\FS_s)\le\Bigl(1-\frac sR\Bigr)\fE(\FS_0)+\frac sR\,\fE(\FS_R)
 \le\|\FS_0\|_\infty+\frac{\bar\rho_{k_0}s+\log N_k}k .
\end{equation}

\subsection{The Measured Flag and a Nearby Flag}\label{sec:seg-flag}
The following constants leave room both for rounding the eigenvalues and for perturbing the flag. Set
\begin{equation}\label{eq:threshold}
 s_k=k\|\FS_0\|_\infty+\log N_k+\log\ce+2k,\qquad
 C_2=\bar\rho_{k_0}+k_0+3 .
\end{equation}
The threshold \(s_k\) depends only on \(k\) and the standing data (\S\ref{sec:standing-data}),
while \(C_2\) depends only on the standing data.
In particular, both are independent of \(y\) and the flag.

Assume \(R\ge s_k\). Define the \emph{measured flag} \(F'\) of \(y\) by
\begin{equation}\label{eq:measured}
 \ell_i=\lfloor\mu_i\rfloor+k-k_0,\qquad
 F'_\ell=\operatorname{span}\{f_i:\ell_i\le\ell\}.
\end{equation}
By \eqref{eq:p4-spectral}, the orders \(\ell_i\) are nonnegative integers, uniformly bounded at fixed \(k\).
At a maximum of \(y\), \eqref{eq:p4-below} and \eqref{eq:p4-logsum} give
\(R\min_i\ell_i\le R(\min_i\mu_i+k-k_0)\le k\|\FS_0\|_\infty+\log\ce<R\),
so their minimum is zero.
The multiplicities sum to \(N_k\), so only finitely many types occur.
Each \(F'_\ell\) is a sum of whole eigenspaces of \(\Upsilon_y\), hence
\(R\) and \(\Hilb_k(y)\) determine \(F'\) independently of the basis.
Since \(K\) preserves \(\phi_0,\nu,y\), it preserves both Hilbert norms
and commutes with \(\Upsilon_y\), so it preserves each \(F'_\ell\). The stabilizer of \(F'_\ell\) in \(G\) is Zariski closed and contains the Zariski dense subgroup \(K\). Hence \(G\) preserves \(F'\).

For flags of the same type, let \(\operatorname{pr}_{F_\ell}\) be the
\(\Hilb_k(0)\)-orthogonal projection onto \(F_\ell\). Using the operator
norm induced by \(\Hilb_k(0)\), define the distance
\begin{equation}\label{eq:flag-distance}
 \operatorname{dist}(F,\widetilde F)=
 \max_\ell\|\operatorname{pr}_{F_\ell}-\operatorname{pr}_{\widetilde F_\ell}\|_{\mathrm{op}} .
\end{equation}
Rounding has a one-sided effect. In passing from \(e^{k\FS_s}\)
to \(e^{kv_s(F')}\), each summand in \eqref{eq:p4-logsum} acquires
the factor \(e^{-s(k-k_0)}e^{s(\mu_i-\lfloor\mu_i\rfloor)}\)
by \eqref{eq:flag-potential}. The second exponential lies in
\([1,e^s]\), so
\begin{equation}\label{eq:p4-rounded}
  0\le v_s(F')-\FS_s+\frac{(k-k_0)s}k\le\frac sk
  \qquad\text{on }X\quad(s\ge0).
\end{equation}

\Needspace{4\baselineskip}
\begin{lemma}\label{lem:nearby-flag}
Let \(F\) be a \(G\)-invariant flag of the same type as \(F'\).
For \(s\in[s_k,R]\), set
\begin{equation}\label{eq:shift}
 h=\Bigl(1+\frac1k\Bigr)s,\qquad z=v_s(F)+h,\qquad g=\fE(z).
\end{equation}
If \(\|v_s(F)-v_s(F')\|_\infty<1\), then \(\gamma_s\le z\) and \(0\le g/s\le C_2/k\).
\end{lemma}

\begin{proof}
In \eqref{eq:p4-rounded}, replacing \(F'\) by \(F\) changes the
potential by less than \(1\). Adding \(h\) gives
\begin{equation}\label{eq:p4-z}
 \FS_s+\frac{(k_0+1)s}k-1\le z\le\FS_s+\frac{(k_0+2)s}k+1 .
\end{equation}
The left side is at least \(\gamma_s\) by \eqref{eq:p4-below} and
\(s\ge s_k\ge k+\log\ce\). Since \(\fE\) is monotone and commutes with adding
constants, the upper bound and \eqref{eq:p4-energy} give
\begin{equation*}
 0=\fE(\gamma_s)\le g\le
 \frac{(\bar\rho_{k_0}+k_0+2)s+k\|\FS_0\|_\infty+\log N_k+k}k
 \le\frac{C_2s}k ,
\end{equation*}
where the last inequality uses \(k\|\FS_0\|_\infty+\log N_k+k\le s_k\le s\).
\end{proof}

\section{The Slope Comparison Theorem}\label{sec:selection}
The estimates in \cref{sec:adjoint} hold for each fixed flag, with a
threshold that can depend on the flag. The comparison of nearby flags in \cref{sec:segment} supplies neighbourhoods that let us use only finitely many such thresholds. We also make the dependence on \(b,k\) explicit and record the effect of normalized base change. Recall that the standing data (\S\ref{sec:standing-data})
include a \(G\)-linearization of \(rL\).

\Needspace{18\baselineskip}
\begin{theorem}[Quantitative Slope Comparison]\label{thm:selection}
There are an integer \(b_0\) and a constant \(C_*>0\) depending only on the
standing data. Fix a flag tolerance \(\varepsilon_{\mathrm{flag}}>0\),
an integer \(b\ge b_0\) and a multiple \(k\ge b^2\) of \(r\). One can
choose a threshold \(R_0\ge s_k\), with \(s_k\) from \eqref{eq:threshold}, an integer
\(d\ge1\) and finitely many \(G\)-invariant weighted flags
\(F^{(1)},\dots,F^{(N)}\) in \(H^0(X,kL)\), called the \emph{centres},
with the following properties. Their adjoint models, after normalized
base change of degree \(d\), are normal ample \(G\)-equivariant test
configurations with reduced central fibre.

Let \(y\) be a smooth normalized \(K\)-invariant Kähler potential with
\(R=\sup_X y\ge R_0\) and \(\fM(y)\le0\).
For its measured flag \(F'\) in \eqref{eq:measured}, the data \(R\)
and \(\Hilb_k(y)\) select a centre \(F\) of the same type with
\(\operatorname{dist}(F,F')<\varepsilon_{\mathrm{flag}}\) in the flag
distance \eqref{eq:flag-distance}. The corresponding test configuration
\(\XX\) satisfies
\begin{equation*}
\begin{aligned}
 \frac{\hat\fJ_T(y)}R-C_*\Big(\frac1b+\frac1k\Big)
 &\le\frac{\fJ_T^{\NA}(\XX)}d\le1+\frac2k,\\
 \frac{\DF(\XX)}d
 &\le\frac{\fM(y)}R+C_*\Big(\frac1b+\frac bk\Big).
\end{aligned}
\end{equation*}
\end{theorem}

The centres, \(R_0\) and \(d\) are fixed before \(y\) is known.
The error bounds are uniform in the flag and the flag tolerance.

\subsection{Construction of the Finite List}\label{sec:finite-list}
We construct the list before choosing \(y\). For \cref{thm:main-selection}
we also prescribe the interval \([0,S_k]\). Its endpoint \(S_k\) is
arbitrary, whereas the flag estimates require \(s_F\ge s_k\)
with \(s_k\) from \eqref{eq:threshold}.

\smallskip\noindent\emph{The Comparison Parameters.}
Choose \(b_0>c\) so that \(kL\) is very ample for \(k\ge b_0^2\).
Fix \(\varepsilon_{\mathrm{flag}},b,k\) as in the theorem. Then \(k>k_0\)
and \(kL\) is linearized.

The spectral bounds \eqref{eq:p4-spectral} and rounding \eqref{eq:measured}
give finitely many \emph{allowed types}. For each type, the \(G\)-invariant
flags form a compact set, the intersection of the closed fixed loci
of the group elements in the flag variety. For each such \(F\) take
the adjoint model \((\mathcal Z_F,\mathcal A_F)\) in \eqref{eq:adjoint-model}
and write \(A_F\) for the pulled-back polarization. Fix the generators
of \cref{lem:finite-adjoint-witness}. Choose an integer
\emph{comparison parameter} \(s_F\ge s_k\) so that at \(s=s_F\),
\begin{equation}\label{eq:fixed}
\begin{aligned}
 \fM^{\NA}(A_F)&\le\mathcal B_s/s+1/k, &\qquad \log Q_s/s&\le1/k,\\
 \hat\fJ_T(p_s)/s&\le\fJ_T^{\NA}(A_F)+1/k, &
 \fJ^{\NA}(A_F)&\le-\fE(p_s)/s+1/k .
\end{aligned}
\end{equation}
For fixed \(F\), all four estimates hold for sufficiently large \(s\)
by \cref{lem:finite-adjoint-witness} and \eqref{eq:p5-slopes}.

\smallskip\noindent\emph{Approximation by the Model Ray.}
For \cref{thm:main-selection}, write \(w^\circ=w-\fE(w)\) and let
\(u_s^{\mathcal Z_F}\) denote the normalized weak ray from \(0\) of the
adjoint model before base change, with \(s=-\log|\tau|^2\).
Before taking the finite subcover, require in addition that
\begin{equation*}
 s_F\ge S_k,\qquad d_1(p_{s_F}^\circ,u_{s_F}^{\mathcal Z_F})\le s_F/k .
\end{equation*}
\looseness=-1 Before subtracting its Monge--Ampère energy, the compatible weak ray has locally bounded
weights on the model \cite[Proposition~2.7]{berman16}. On the common
resolution its logarithmic terms in the product marking agree with
those of \(p_s\) by \eqref{eq:p5-local}. Compactness over \(|\tau|\le e^{-1/2}\) therefore bounds the difference between this ray and \(p_s\) by some \(B_F\) for \(s\ge1\). Normalization at most doubles this bound
since \(\fE\) is monotone and commutes with constant shifts. For normalized \(u,w\) with \(\|u-w\|_\infty\le D\), comparison
through \(w+D\) in \eqref{eq:s2-d1} gives \(d_1(u,w)\le2D\).
Thus \(s_F\ge4kB_F\) suffices for the distance estimate.

Choosing \(s_F\) also fixes \(h,z,g\) in \eqref{eq:shift} and
\(p=p_{s_F}+h\), \(g'=\fE(p)\) in \eqref{eq:gaps}.

\smallskip\noindent\emph{The Centres.}
The invariants of the adjoint model can jump as the flag varies.
We keep the model fixed and vary only the flag potential at \(s_F\).
Using the distance \eqref{eq:flag-distance}, set
\begin{subequations}
\begin{equation}\label{eq:open}
 \mathcal U_F=\big\{\widetilde F:\ \operatorname{dist}(\widetilde F,F)<\varepsilon_{\mathrm{flag}},\
 \|v_{s_F}(\widetilde F)-v_{s_F}(F)\|_\infty<1\big\}.
\end{equation}
To check that this is open among flags of the given type, take a
\(\Hilb_k(0)\)-orthonormal basis \((\widetilde f_i)\) adapted to
\(\widetilde F\). The form \(H_s(\widetilde F)\) with orthonormal
basis \((e^{-s\ell_i/2}\widetilde f_i)\) has dual form
\begin{equation}\label{eq:dual-norm}
 H_s(\widetilde F)^*=\sum_i e^{-s\ell_i}\widetilde f_i\otimes\overline{\widetilde f_i},
 \qquad e^{kv_s(\widetilde F)(x)}
 =H_s(\widetilde F)^*(\mathrm{ev}_x,\mathrm{ev}_x).
\end{equation}
\end{subequations}
Here \(\mathrm{ev}_x\) denotes evaluation at \(x\), measured in the metric \(k\phi_0\), and
\(v_s(\widetilde F)=\FS(H_s(\widetilde F))\) by \eqref{eq:bergman}.
Let \(\ell_{\max}=\max_i\ell_i\). Summation by parts in \eqref{eq:dual-norm}
gives \(e^{-s\ell_{\max}}\Hilb_k(0)^*\) plus a sum of the orthogonal
projections onto \(\widetilde F_\ell\), represented by
\(\sum_{\ell_i\le\ell}\widetilde f_i\otimes\overline{\widetilde f_i}\),
with coefficients \(e^{-s\ell}-e^{-s(\ell+1)}\) for \(\ell<\ell_{\max}\).
Thus the dual form varies continuously. Since the coefficients are
nonnegative, \(e^{kv_s(\widetilde F)}\ge e^{-s\ell_{\max}}e^{k\FS_0}\).
At fixed \(s=s_F\) the right side has a positive minimum on \(X\)
by very ampleness. Taking logarithms therefore preserves continuity in \(C^0(X)\), so \(\mathcal U_F\) is open.

By compactness, finitely many of the neighbourhoods \(\mathcal U_F\) cover the \(G\)-invariant flags of allowed types. Fix an ordering \(F^{(1)},\dots,F^{(N)}\) of their centres and set
\(R_0=\max_i s_{F^{(i)}}\ge s_k\ge2k\).
For \(b=\lfloor\sqrt{k}\rfloor\) and \(\varepsilon_{\mathrm{flag}}=1\),
their adjoint models before base change form \(\mathcal T_{k,S_k}\)
in \cref{thm:main-selection}.

\smallskip\noindent\emph{Normalized Base Change.}
For an adjoint model \((\mathcal Z,\mathcal A)\), write \(A\) for the
pullback of \(\mathcal A\) to \(W\). Its normalized base change
\((\mathcal Z_d,\mathcal A_d)\) of degree \(d\ge1\) (\cref{sec:s2-rays})
is a normal test configuration as in the proof of \cite[Proposition~7.16]{bhj}.
Its polarization is ample, being the pullback of an ample polarization by a finite morphism. The \(\C^*\)-action combines multiplication on the new base with the \(d\)-th power of the original action on \(\mathcal Z\). It commutes with \(G\), and both
actions lift to the normalization \cite[Tag~035Q]{stacks}.

By the reduced fibre theorem \cite[Tag~09IJ]{stacks}, as applied in
\cite[Proposition~7.16]{bhj}, there is an integer \(d_{\mathcal Z}\ge1\)
such that the central fibre is reduced whenever \(d_{\mathcal Z}\mid d\).
For these degrees,
\(\DF(\mathcal Z_d,\mathcal A_d)=\fM^{\NA}(\mathcal Z_d,\mathcal A_d)=d\,\fM^{\NA}(A)\)
\cite[Propositions~7.15 and~7.16]{bhj}. By \eqref{eq:s2-base-change},
\(\fJ_T^{\NA}(\mathcal Z_d,\mathcal A_d)=d\,\fJ_T^{\NA}(A)\), and the
projection formula gives
\(\fJ_\omega^{\NA}(\mathcal Z_d,\mathcal A_d)=d\,\fJ_\omega^{\NA}(A)\).

Take \(d\) divisible by \(d_{\mathcal Z_F}\) for every centre \(F\).
The normalized base changes \((\mathcal Z_{F,d},\mathcal A_{F,d})\)
are the configurations in \cref{thm:selection}.

\subsection{Proof of the Slope Comparison Theorem}\label{sec:sel-proofs}
Let \(F'\) be the measured flag of \(y\). Every centre \(F\) with \(F'\in\mathcal U_F\)
yields the reduced \(J\)-norm bound \eqref{eq:norm} and the non-Archimedean
\(K\)-energy bound \eqref{eq:direct-comparison} using the same comparison
parameter \(s_F\). The list order matters only if several centres qualify.

\begin{proof}[Proof of \cref{thm:selection}]
By \eqref{eq:measured}, \(R\) and \(\Hilb_k(y)\) determine \(F'\).
Take the first centre \(F\) of the same type passing both tests in \eqref{eq:open} and set
\((\XX,\LL)=(\mathcal Z_{F,d},\mathcal A_{F,d})\).
Put \(s=s_F\), \(\gamma=\gamma_s\) and \(v_s=v_s(F)\).
Since \(s_k\le s\le R_0\le R\), \eqref{eq:open},
\cref{lem:nearby-flag} and \(v_s\le p_s\) give
\begin{equation*}
 \gamma\le z=v_s+h\le p,\qquad
 0\le g/s\le C_2/k,\qquad h/s=1+1/k .
\end{equation*}
By \cref{lem:sign-segment-bounds}, the bounded potential \(\gamma\)
has finite entropy and satisfies \(\fE(\gamma)=0\). Hence
\cref{prop:finite-comparison} applies with \(u=\gamma\).

\smallskip\noindent\emph{The Reduced \(J\)-Norm.}
First control the gap \(g'\) between \(\gamma\) and the shifted adjoint
potential. Divide \eqref{eq:p5-jensen} by \(bs\) and use
\eqref{eq:seg-segment}, the bound on \(\log Q_s\) in \eqref{eq:fixed}
and \(0<b-c<b\). For \(C_*\) sufficiently large this gives
\begin{equation}\label{eq:gap}
 0\le\frac{g'}s\le\frac{\bar\theta+c(1+1/k)+1/k}b+\frac{(n+1)C_2}k
 \le C_*\Big(\frac1b+\frac1k\Big).
\end{equation}
By \eqref{eq:gap-order}, passing from \(\gamma\) to \(p\) can decrease
the reduced supremum by at most \(g'\). Since adding \(h\) leaves it unchanged,
\eqref{eq:p3-ST} gives
\begin{equation*}
 \hat\fJ_T(p_s)\ge\hat\fJ_T(\gamma)-g'=\frac sR\,\hat\fJ_T(y)-g'.
\end{equation*}
For the upper bound, substitute \(\fE(p_s)=g'-h\) in \eqref{eq:fixed}.
Since \(g'\ge0\), this gives \(\fJ^{\NA}(A_F)\le(h-g')/s+1/k\le1+2/k\).
Combining the reduced estimate in \eqref{eq:fixed} with \eqref{eq:gap}
and taking the trivial twist in \eqref{eq:na-reduced} gives, after enlarging \(C_*\),
\begin{equation}\label{eq:norm}
 \frac{\hat\fJ_T(y)}R-C_*\Big(\frac1b+\frac1k\Big)\le\fJ_T^{\NA}(A_F)\le\fJ^{\NA}(A_F)\le1+\frac2k .
\end{equation}

\smallskip\noindent\emph{The \(K\)-Energy.}
By \eqref{eq:fixed}, \cref{prop:finite-comparison} and
\eqref{eq:seg-segment},
\begin{equation}\label{eq:direct-comparison}
\begin{aligned}
 \fM^{\NA}(A_F)&\le\frac{\mathcal B_s}s+\frac1k\\
 &\le\frac{\fM(\gamma)}s+\bar\theta\frac{g'}s
       +n(b-c)\frac gs+\frac2k\\
 &\le\frac{\fM(y)}R+C_*\Big(\frac1b+\frac bk\Big).
\end{aligned}
\end{equation}
The last line uses \eqref{eq:gap} and \(g/s\le C_2/k\). We choose a single \(C_*\) for both estimates. Applying the scaling formulas of \cref{sec:finite-list} to \eqref{eq:norm} and
\eqref{eq:direct-comparison} gives the asserted bounds for \(\XX\).
Finally, the conditions on the type and the flag distance hold by the definition \eqref{eq:open}.
\end{proof}

\begin{proof}[Proof of \cref{thm:main-selection}]
Take \(k_{\min}=b_0^2\), \(b=\lfloor\sqrt k\rfloor\) and
\(\varepsilon_{\mathrm{flag}}=1\). For the prescribed \(S_k\) use the list
constructed in \cref{sec:finite-list}. Let \(\XX=\mathcal Z_F\) be the
selected model before base change, with \(S_k\le s_F\le R_0\le R\). The two slope
bounds follow from \eqref{eq:norm} and \eqref{eq:direct-comparison}.

At \(s_F\) we have \(\gamma_{s_F}\le p\), \(\fE(\gamma_{s_F})=0\) and
\(p_{s_F}^\circ=p-g'\). Hence \eqref{eq:s2-d1} gives
\(d_1(\gamma_{s_F},p)=d_1(p,p_{s_F}^\circ)=g'\). The compatible ray remains geodesic after we subtract its Monge--Ampère energy, which is affine in \(s\). Since both
geodesics start at \(0\), convexity of \(d_1\) \cite[Proposition~5.1]{bdl}
and our choice of \(s_F\) give
\begin{equation*}
 \frac{d_1(u_s^{\XX},\gamma_s)}s
 \le\frac{d_1(u_{s_F}^{\XX},\gamma_{s_F})}{s_F}
 \le\frac1k+\frac{2g'}{s_F}
 \le C_*\Big(\frac1b+\frac1k\Big)\qquad(0<s\le s_F),
\end{equation*}
where \(C_*\) is taken large enough to absorb \(1/k\) plus twice the
explicit bound in \eqref{eq:gap}. Increasing \(C_*\) preserves the bounds
in \cref{thm:selection}.
Since \(\sqrt k/2\le b\le\sqrt k\), all three estimates in
\eqref{eq:selection-bounds} follow with \(C=3C_*\).
\end{proof}

\Needspace{4\baselineskip}
\begin{remark}[Twisted Slope Comparison]\label{rem:twisted-selection}
Fix \(\alpha_{\max}>0\) and set \(c=k_0+\lceil\alpha_{\max}\rceil\).
\Cref{thm:selection} still holds, with \(b_0\) and \(C_*\) now allowed to depend on \(\alpha_{\max}\).
One can choose the centres, \(R_0\) and \(d\) so that, for each admissible \(y\),
the same test configuration \(\XX\) also satisfies
\begin{equation*}
 \frac{\DF(\XX)+\alpha\fJ_\omega^{\NA}(\XX)}d
 \le\frac{\fM_\alpha(y)}R+C_*\Big(\frac1b+\frac bk\Big)
 \qquad(0\le\alpha\le\alpha_{\max}).
\end{equation*}
No sign assumption on \(\fM_\alpha(y)\) is needed for \(\alpha>0\).
\end{remark}
\begin{proof}
Choose \(b_0>c\) as in \cref{sec:finite-list}, keeping \(k_0\) unchanged in
the Hilbert norm \eqref{eq:hilbert} and the measured flag \eqref{eq:measured}.
The argument of \cref{sec:adjoint} applies since \(b>c>0\) and
\(\theta=\rho+c\omega>0\). In fact
\(\theta_\alpha=\theta-\alpha\omega\ge\rho+k_0\omega>0\)
throughout the interval. When choosing \(s_F\)
in \eqref{eq:fixed}, also require \(\lvert\fJ_\omega(p_s)/s-\fJ_\omega^{\NA}(A_F)\rvert\le1/k\), which the slope formula allows as in \eqref{eq:p5-slopes}. The extra slope error
is then at most \(\alpha_{\max}/k\) for all \(\alpha\in[0,\alpha_{\max}]\). Thus one
cover suffices, and \(R\) and \(\Hilb_k(y)\) alone select the centre \(F\).

Replacing \(\theta\) by \(\theta_\alpha\) in \eqref{eq:comparison} adds
\(\alpha\fJ_\omega(p_s)\) to \(\mathcal B_s\). By \eqref{eq:pair-upper}
and \eqref{eq:p5-chi-monotone} for \(\theta_\alpha\),
\begin{equation*}
 \fM_\alpha^{\NA}(A_F)
 \le \frac{\mathcal B_s+\alpha\fJ_\omega(p_s)}s+\frac{1+\alpha}k
 \le \frac{\fM_\alpha(\gamma)}s+\bar\theta\frac{g'}s
       +n(b-c)\frac gs+\frac{2+\alpha}k .
\end{equation*}
Here \(\overline{\theta_\alpha}=\bar\theta-n\alpha\le\bar\theta\) and
\(\fH+c\fJ_\omega-\fJ_{\theta_\alpha}=\fM_\alpha\).
Since \(\fM(\gamma)\le(s/R)\fM(y)\le0\), the proof of \eqref{eq:seg-segment}
with this \(\theta\) gives \(\fH(\gamma)+c\fJ_\omega(\gamma)\le\bar\theta s\)
for \eqref{eq:gap}. The bound \(g/s\le C_2/k\) still uses \eqref{eq:seg-endpoint}
with \(k_0\).
Convexity also gives \(\fM_\alpha(\gamma)/s\le\fM_\alpha(y)/R\)
even when \(\fM_\alpha(y)>0\). The scaling formulas of \cref{sec:finite-list} complete the proof.
\end{proof}

\Needspace{4\baselineskip}
\subsection{No Escape and the Reduced Quotient}\label{sec:no-escape}\label{sec:distant}
Under the reduced uniform \(K\)-stability hypothesis of \cref{cor:flow-convergence},
\cref{thm:main-selection} gives a threshold \(R_*\) such that every
smooth \(K\)-invariant Kähler potential \(u\) satisfies
\begin{equation}\label{eq:no-escape}
 \fM(u)\le0\quad\Longrightarrow\quad \hat\fJ_T(u)<R_* .
\end{equation}
Indeed, choose a multiple \(k\ge k_{\min}\) of \(r\) with
\((1+\delta)\Psi_k<\delta/2\) and use \cref{thm:main-selection} with \(S_k=k\). Set \(R_*=R_0\). Suppose \(\fM(u)\le0\) and
\(R_T=\hat\fJ_T(u)\ge R_*\). By definition of \(\hat\fJ_T\), we can pick a normalized
translate \(y=\sigma\cdot u\), \(\sigma\in T\), with
\(R=\sup_Xy\le R_T+1\le2R_T\). Since \(T\) is central, \(y\) is
\(K\)-invariant. By \cref{lem:futaki-recentering}, \(\fM(y)=\fM(u)\),
and \(\hat\fJ_T(y)=R_T\) since the orbit is unchanged.

Since \(R\ge R_T\ge R_0\), the algebraic witness \(\XX\) for \(y\) satisfies
\eqref{eq:selection-bounds}. Applying reduced uniform \(K\)-stability to a sufficiently
divisible normalized base change and dividing by its degree gives
\(\fM^{\NA}\ge\delta\fJ_T^{\NA}\) on the original configuration
by \cref{sec:finite-list}. Hence
\begin{equation*}
 \Psi_k<\delta(1/2-\Psi_k)
 \le\delta\Big(\frac{R_T}R-\Psi_k\Big)
 \le\delta\fJ_T^{\NA}\le\fM^{\NA}
 \le\frac{\fM(y)}R+\Psi_k\le\Psi_k ,
\end{equation*}
a contradiction. This proves \eqref{eq:no-escape}.

\Needspace{4\baselineskip}
To estimate the quotient without assuming stability, we use both sides
of \eqref{eq:norm}. The upper bound matters because the \(K\)-energy
can be negative.

\begin{corollary}[Distant Potentials]\label{cor:distant-potential}
Suppose \(\fM\) is \(T\)-invariant. First choose a sufficiently large
\(C_{\mathrm q}\ge C_*\), then increase \(b_0\) as needed. Both depend only
on the standing data (\S\ref{sec:standing-data}). Take the data and centres
of \cref{thm:selection} for this \(b_0\).
Let \(u\) be a smooth \(K\)-invariant Kähler potential with
\(\fM(u)\le0\) and \(R_T=\hat\fJ_T(u)\ge R_0\).
Choose a normalized translate \(y=\sigma\cdot u\), \(\sigma\in T\),
with \(R=\sup_X y\le R_T+1\). The test configuration \((\XX,\LL)\) that \cref{thm:selection} gives for \(y\) satisfies
\begin{equation*}
\begin{aligned}
 0<1-C_{\mathrm q}(1/b+1/k)&\le \fJ_T^{\NA}(\mathcal X,\mathcal L)/d\le1+2/k,\\
 \DF(\mathcal X,\mathcal L)/d&\le \fM(u)/R_T+C_{\mathrm q}(1/b+b/k),\\
 \DF(\mathcal X,\mathcal L)/\fJ_T^{\NA}(\mathcal X,\mathcal L)&\le \fM(u)/R_T+C_{\mathrm q}/b .
\end{aligned}
\end{equation*}
\end{corollary}

\begin{proof}
As in the proof of \eqref{eq:no-escape}, \(y\) is \(K\)-invariant,
\(\fM(y)=\fM(u)\le0\) and \(\hat\fJ_T(y)=R_T\). Since
\(R_T\le R\le R_T+1\) and \(R_T\ge k\), we have \(R_T/R\ge1-1/k\).
Thus \cref{thm:selection} gives the first line with \(C_{\mathrm q}\ge C_*+1\)
once \(b_0\) is large enough.
By \eqref{eq:M-lower} at \(y\), \(|\fM(u)|\le\bar\rho_{k_0}R\), so
\begin{equation*}
 0\le\frac{\fM(u)}R-\frac{\fM(u)}{R_T}
 =\frac{|\fM(u)|(R-R_T)}{RR_T}\le\frac{\bar\rho_{k_0}}k .
\end{equation*}
The second line now follows from the bound on \(\DF/d\) in
\cref{thm:selection}. Put \(\lambda=\fJ_T^{\NA}/d\) and \(\kappa=\fM(u)/R_T\).
Uniformly in \(u\), we have \(|\kappa|\le 2\bar\rho_{k_0}\) and
\(\lambda=1+O(1/b)\) since \(k\ge b^2\). Increasing \(b_0\) gives
\(\lambda\ge1/2\), so
\begin{equation*}
 \frac{\DF}{\fJ_T^{\NA}}-\kappa
 =\frac{\DF/d-\kappa+\kappa(1-\lambda)}{\lambda}\le \frac{C_{\mathrm q}}b .
\end{equation*}
Choose \(C_{\mathrm q}\) large enough for all three bounds, then increase
\(b_0\) so that \(C_{\mathrm q}(1/b_0+1/b_0^2)\le1/2\).
\end{proof}

\begin{proof}[Proof of \cref{cor:main-destabilizing}]
In \cref{cor:distant-potential}, take \(b\ge b_0\) with \(C_{\mathrm q}/b\le\varepsilon\),
\(k\in r\ZZ\) with \(k\ge b^2\) and \(\varepsilon_{\mathrm{flag}}=1\).
For every \(u\) as in \cref{cor:main-destabilizing}, the definition of \(\hat\fJ_T\) supplies
the required \(\sigma\). Let \(\mathcal T\) be the set of base-changed adjoint models of the centres. The first and last inequalities then give \(\fJ_T^{\NA}>0\) and the asserted quotient bound.
\end{proof}

\section{The Chen--Cheng Continuity Path}\label{sec:path}
The bound \eqref{eq:no-escape} controls potentials only up to translation by \(T\). When \(\fM\) is \(T\)-invariant, the positive twist on the continuity path forces each solution to minimize \(\fJ_\omega\) on its orbit.
This gives an entropy bound for the solution itself.

Following Chen and Cheng \cite{cc2,cc3}, we write the continuity path of
Chen~\cite{chenpath} for~\(0<t\le1\)~as
\begin{equation}\label{eq:continuity}
 S_{\omega_{y_t}}-\bar S=\alpha_t(\operatorname{tr}_{\omega_{y_t}}\omega-n),
 \qquad \alpha_t=\frac{1-t}{t},\qquad \fE(y_t)=0 .
\end{equation}
Multiplying by \(t\) gives \(\operatorname{tr}_{\omega_{y_0}}\omega=n\)
at \(t=0\), solved by \(y_0=0\). Let \(t_*\) be the right endpoint of
the interval of smooth solvability containing \(0\). Zeng \cite[Theorem~1.2]{zeng} and
Hashimoto \cite{hashimoto} independently proved openness at \(t=0\), so \(t_*>0\).
Chen \cite{chenpath} proved openness for \(0<t<1\), even with holomorphic
vector fields (see \cite[Lemma~3.4 and Remark~3.5]{cc3}).

\begin{lemma}\label{lem:path-input}
Suppose \(\fM\) is \(T\)-invariant and \([\omega]\) contains no cscK metric. For \(0<t<t_*\), the normalized solution \(y_t\)
is smooth and \(K\)-invariant, with \(\fM(y_t)\le\fM_{\alpha_t}(y_t)\le0\).
Moreover, \(\hat\fJ_T(y_t)\to\infty\) as \(t\uparrow t_*\).
\end{lemma}

\begin{proof}
Fix \(0<t<t_*\) and write \(y=y_t\). Equation \eqref{eq:continuity}
says that \(S_{\omega_y}-\operatorname{tr}_{\omega_y}(\alpha_t\omega)
=\bar S-n\alpha_t\). Since \(\alpha_t\omega>0\), Berman and Berndtsson
\cite[\S3.1.1 and Theorem~4.5, arXiv numbering]{bb} show that \(y\)
minimizes \(\fM_{\alpha_t}\) among smooth potentials and that \(\omega_y\)
is the unique metric solving \eqref{eq:continuity} for this \(t\).
In their conventions the reference form and twist are
\(\omega/(2\pi)\) and \(\alpha_t\omega/(2\pi)\). By \eqref{eq:mabuchi-variation},
\eqref{eq:variations} and \mbox{\cite[(3.1)--(3.4)]{bb}}, their twisted functional,
normalized to vanish at \(0\), is \(V\fM_{\alpha_t}\) with \(V\) as in \eqref{eq:volume}.
Since \(K\) preserves \(\omega\), uniqueness and normalization imply that \(y\) is \(K\)-invariant.

We use minimality twice. Comparison with \(0\) gives
\(\fM(y)\le\fM_{\alpha_t}(y)\le0\) since \(\fJ_\omega\ge0\).
For \(\sigma\in T\), we compare \(y\) with \(\sigma\cdot y\); their \(K\)-energies are equal and cancel. Dividing by \(\alpha_t>0\) and using
\eqref{eq:s2-JJ} and \eqref{eq:sup-comparison} gives
\[
 \fJ(y)\le n\fJ_\omega(y)\le n\fJ_\omega(\sigma\cdot y)
 \le n^2\hat\fJ(\sigma\cdot y).
\]
Taking the infimum gives \(\sup_Xy\le\fJ(y)+C_0\le n^2\hat\fJ_T(y)+C_0\).
Writing
\begin{equation}\label{eq:log-density}
 \mathcal F=\log(d\nu_y/d\nu),\qquad \fH(y)=\int_X\mathcal F\,d\nu_y ,
\end{equation}
we obtain from \(\fM(y)\le0\), \eqref{eq:entropy} and \eqref{eq:p3-positive}
\begin{equation}\label{eq:p3-twisted}
 \fH(y)\le\fJ_\rho(y)\le\fJ_{\rho+k_0\omega}(y)
 \le\bar\rho_{k_0}\bigl(n^2\hat\fJ_T(y)+C_0\bigr).
\end{equation}

Suppose \(\hat\fJ_T(y_{t_j})\) stays bounded along a sequence
\(t_j\uparrow t_*\). Then \eqref{eq:p3-twisted} bounds the entropy.
To apply the estimates of Chen and Cheng, use
\(S_{\omega_y}=\operatorname{tr}_{\omega_y}\rho-\Delta_{\omega_y}\mathcal F\)
to rewrite \eqref{eq:continuity} as
\begin{equation}\label{eq:p3-coupled}
 \omega_y^n=e^{\mathcal F}\omega^n,\qquad
 \Delta_{\omega_y}\mathcal F=-(\bar S-n\alpha_t)
      +\operatorname{tr}_{\omega_y}(\rho-\alpha_t\omega).
\end{equation}
Since \(t_*>0\), both \(\bar S-n\alpha_t\) and \(\rho-\alpha_t\omega\)
are uniformly bounded in \(C^\infty\) near \(t_*\). Applied to \(y_{t_j}-\sup_Xy_{t_j}\), Chen and Cheng's estimates
\cite[Theorem~3.1, Corollary~3.1 and Remark~3.2]{cc2}
give uniform ellipticity and, by bootstrapping, smooth convergence
along a subsequence. Renormalizing the limit to \(\fE=0\) gives a
solution at \(t_*\). If \(t_*<1\), openness extends the path past
\(t_*\). If \(t_*=1\), the limit is cscK. Both are impossible, so
by \eqref{eq:sup-comparison},
\begin{equation*}
 C_0\bigl(1+d_1(0,y_t)\bigr)\ge\sup_X y_t\ge\hat\fJ_T(y_t)
 \longrightarrow\infty\qquad(t\uparrow t_*).\qedhere
\end{equation*}
\end{proof}

\Needspace{4\baselineskip}
\begin{corollary}[Existence Along the Continuity Path]\label{cor:path-existence}
Under the reduced uniform \(K\)-stability hypothesis of
\cref{cor:flow-convergence}, \(c_1(L)\) contains a cscK metric.
\end{corollary}

\begin{proof}
By \cref{lem:futaki-recentering}, testing the hypothesis on products shows that \(\fM\) is \(T\)-invariant.
If \([\omega]\) contained no cscK metric, \cref{lem:path-input} would
contradict \eqref{eq:no-escape}. Scaling by \(1/(2\pi)\) gives the result.
\end{proof}

\section{The Pseudo-Calabi Flow}\label{sec:flow}\label{sec:growth}
If \(T\) preserves \(\fM\), a bound on the reduced supremum along a sequence
\(t_j\to\infty\) suffices for convergence of the flow. Under equivariant \(K\)-semistability, the bound on the reduced quotient gives the growth bound \eqref{eq:growth}.

We run Chen and Zheng's pseudo-Calabi flow \cite{cz} from the reference metric, normalized by \(\fE=0\),
\begin{equation}\label{eq:pcf}
 \Delta_{\omega_{\psi_t}}\dot\psi_t=\bar S-S_{\omega_{\psi_t}},
 \qquad \psi_0=0,\qquad \fE(\psi_t)=0 .
\end{equation}
With the conventions of \eqref{eq:operators}, the accumulated \(K\)-energy dissipation is
\begin{equation}\label{eq:dissipation}
 \mathcal W(t)=\int_0^t\int_X |\partial\dot\psi_{t'}|^2_{\omega_{\psi_{t'}}}\,d\nu_{\psi_{t'}}\,dt' .
\end{equation}

Chen, Cheng and Xu \cite[Theorem~1.1]{ccx} prove smooth existence for
all \(t\ge0\) and uniqueness of the evolving metric. Their normalization
differs from ours by a function of time. Since \(K\) preserves the initial
form and the equation, uniqueness and normalization imply that \(\psi_t\) is \(K\)-invariant. The first variation \eqref{eq:mabuchi-variation} and
integration by parts \cite[\S4.1]{ccx} give
\begin{equation}\label{eq:drop}
 \frac d{dt}\fM(\psi_t)=\int_X\dot\psi_t\,\Delta_{\omega_{\psi_t}}\dot\psi_t\,d\nu_{\psi_t}
 =-\int_X|\partial\dot\psi_t|^2_{\omega_{\psi_t}}\,d\nu_{\psi_t}=-\mathcal W'(t).
\end{equation}
The difference between the two normalizations drops out. Since \(\fM(0)=0\), we obtain
\(\fM(\psi_t)=-\mathcal W(t)\le0\).

\Needspace{4\baselineskip}

\begin{proof}[Proof of \cref{cor:flow-convergence}]
By \eqref{eq:no-escape}, \(\hat\fJ_T(\psi_t)<R_*\) for all \(t\).
At each integer time \(j\), choose \(\sigma_j\in T\) with
\(\hat\fJ(\sigma_j\cdot\psi_j)<R_*\). Then \eqref{eq:d1-sup} gives
\(d_1(0,\sigma_j\cdot\psi_j)<2R_*\).
These automorphisms lie in \(\operatorname{Aut}^0(X)\) and preserve
\(\fM\) by \cref{lem:futaki-recentering}. Hence Chen, Cheng and Xu
\cite[Corollary~4.5]{ccx} give smooth exponential convergence of the
original flow to a cscK metric in \([\omega]\). Scaling by \(1/(2\pi)\)
gives one in \(c_1(L)\). The same convergence from every smooth Kähler
form in \([\omega]\) now follows from \cite[Corollary~1.3]{ccx}.
\end{proof}

\Needspace{4\baselineskip}
We next ask how fast the flow can grow under semistability. We apply
\eqref{eq:reduced-quotient} to individual slices and differentiate in
the original coordinates, so no time-dependent recentring is needed.

\begin{corollary}[Growth Under Semistability]\label{cor:flow-growth}
Suppose \(\DF\ge0\) on all normal ample \(G\)-equivariant test configurations of all exponents, including products. Then \(\fM\) is \(T\)-invariant and, along the flow \eqref{eq:pcf} with dissipation \eqref{eq:dissipation},
\begin{equation}\label{eq:growth}
 \log\bigl(1+\fJ_\omega(\psi_t)+\mathcal W(t)\bigr)=o(t).
\end{equation}
If \(c_1(L)\) contains no cscK metric, then
\(\mathcal W(t)=o(\hat\fJ_T(\psi_t))\) and there is a sequence of normal ample \(G\)-equivariant test configurations with reduced central fibres and positive reduced \(J\)-norm along which \(\DF/\fJ_T^{\NA}\) tends to zero.
\end{corollary}

\begin{proof}
By \cref{lem:futaki-recentering}, testing the hypothesis on products shows that \(\fM\) is \(T\)-invariant.
If a cscK metric exists, the flow converges smoothly
\cite[Corollary~1.3]{ccx}. The Poisson equation for the fixed form
\(\omega\) and the normalization \(\fE=0\) then give smooth convergence
of the potentials. Hence \(\fJ_\omega(\psi_t)\) and
\(\mathcal W(t)=-\fM(\psi_t)\) stay bounded.

Suppose \([\omega]\) contains no cscK metric. If
\(\hat\fJ_T(\psi_{t_j})\le B\) along some \(t_j\to\infty\), then \eqref{eq:s2-sup} and \eqref{eq:d1-sup} give \(\sigma_j\in T\) with
\(d_1(0,\sigma_j\cdot\psi_{t_j})<2(B+1)\). Since \(T\) preserves \(\fM\),
Chen, Cheng and Xu \cite[Corollary~4.5]{ccx} would then give a cscK limit.
Thus \(\hat\fJ_T(\psi_t)\to\infty\).

Fix \(0<\varepsilon\le1\). Since \(\fM(\psi_t)=-\mathcal W(t)\le0\),
\cref{cor:main-destabilizing} gives, at every sufficiently late time,
a test configuration with
\begin{equation*}
 0\le\frac{\DF}{\fJ_T^{\NA}}
 \le\varepsilon-\frac{\mathcal W(t)}{\hat\fJ_T(\psi_t)} .
\end{equation*}
Thus \(\mathcal W(t)/\hat\fJ_T(\psi_t)\le\varepsilon\) for all sufficiently
large \(t\). Sending \(\varepsilon\) to zero also gives a sequence of test configurations whose quotients tend to zero.

For the growth estimate, put \(u=\psi_t\) and \(\mathcal J(t)=\fJ_\omega(u)\).
By \eqref{eq:sup-comparison} and \eqref{eq:s2-JJ}, we have
\(\hat\fJ_T(u)\le\hat\fJ(u)\le\fJ(u)+C_0\le n\mathcal J(t)+C_0\).
Hence \(\mathcal J(t)\to\infty\) and \(\mathcal W(t)=o(\mathcal J(t))\).

We bound the derivative of \(\mathcal J\) by the dissipation rate.
Write the mixed means in \eqref{eq:monge-ampere} as
\begin{equation}\label{eq:mixed-means}
 \mathfrak e_i=\frac1{V_\omega}\int_X u\,\omega_u^i\wedge\omega^{n-i}
 \qquad(0\le i\le n).
\end{equation}
By integration by parts, the fact that the means \eqref{eq:mixed-means} decrease in \(i\), and \eqref{eq:chen-omega},
\begin{equation*}
 \int_X|\partial u|_{\omega_u}^2\,d\nu_u
 =n(\mathfrak e_{n-1}-\mathfrak e_n)
 \le\sum_{i=0}^{n-1}(\mathfrak e_i-\mathfrak e_n)=(n+1)\mathcal J.
\end{equation*}
Differentiating \eqref{eq:chen-omega} as in \cite[\S4.1]{ccx} gives
\(\mathcal J'=-\int_Xu\,\Delta_{\omega_u}\dot u\,d\nu_u\).
Integration by parts, Cauchy--Schwarz and \eqref{eq:drop} yield
\(\lvert\mathcal J'\rvert^2\le(n+1)\mathcal J\,\mathcal W'\).

Choose \(t_0\) so that \(1+\mathcal W\le\varepsilon(1+\mathcal J)\)
for \(t\ge t_0\). Then
\begin{equation}\label{eq:log-growth}
 \Lambda(t)=\log(1+\mathcal J(t)),\qquad
 |\Lambda'|^2\le(n+1)\frac{\mathcal W'}{1+\mathcal J}
 \le(n+1)\varepsilon\frac{\mathcal W'}{1+\mathcal W}.
\end{equation}
By Cauchy--Schwarz in time and \eqref{eq:log-growth},
\begin{equation*}
 \bigl(\Lambda(t)-\Lambda(t_0)\bigr)^2
 \le(n+1)\varepsilon t\log(1+\mathcal W(t))
 \le(n+1)\varepsilon t\,\Lambda(t).
\end{equation*}
Since \(\Lambda(t)\to\infty\), dividing by \(t\Lambda(t)\) gives
\(\limsup_{t\to\infty}\Lambda(t)/t\le(n+1)\varepsilon\).
Letting \(\varepsilon\downarrow0\) proves \eqref{eq:growth}, since
\(\mathcal W=o(\mathcal J)\).
\end{proof}

\section*{Acknowledgments and Tool Disclosure}
This note grew out of my attempt to understand \(K\)-stability and the
existence of cscK metrics on polarized projective manifolds, a topic that
has fascinated me since graduate school. Amid the recent rise of AI-augmented mathematical research, I
asked two basic questions that guided this work.
First, a single smooth Kähler potential already carries algebraic information
that helps construct a test configuration. Why, then, should one pass to
infinity along a limiting geodesic ray, only to return to algebraic test
configurations through the delicate process of entropy approximation
\cite{li,tru} --- can we avoid this detour by working directly with
a single smooth potential at finite distance?
Second, could the Chen--Cheng continuity path and the pseudo-Calabi flow
play the same roles in the uniform Yau--Tian--Donaldson problem as Aubin's
path and the Kähler--Ricci flow do in the Fano case? The entropy and \(K\)-energy estimates
\eqref{eq:p5-jensen} and~\eqref{eq:direct-comparison} of Sections~\ref{sec:adjoint} and~\ref{sec:selection}, together with standard tools from birational
geometry, make this shortcut possible. For any proposed positive margin of uniform \(K\)-stability, a potential as in \cref{cor:main-destabilizing} with sufficiently large reduced
supremum would yield, after recentring, a test configuration violating that margin.

I thank Yulun Xu for telling me about his beautiful  work
with Chen and Cheng~\cite{ccx}. More broadly, I thank Xiuxiong Chen for
bringing the subject to my attention --- I still vividly recall those sunny mornings when he discussed Calabi's papers with us at Stony Brook --- and for building a dynamic and enthusiastic research group in geometry that constantly encourages me to
attempt more and reach further.

\medskip
\noindent\textbf{AI-use disclosure.} The author used Anthropic Claude Code and OpenAI Codex as
interactive research and writing tools. These tools assisted with
exploratory discussion, testing and refinement of ideas, literature
and source organization, code development and verification, mathematical
error checking, and editorial revision. The author takes full
responsibility for~the~content presented.

\appendix
\crefalias{section}{appendix}

\Needspace{4\baselineskip}
\section{Constants and Their Dependencies}\label{app:constants}
\begin{figure}[htbp]
\centering
\includegraphics[width=\linewidth]{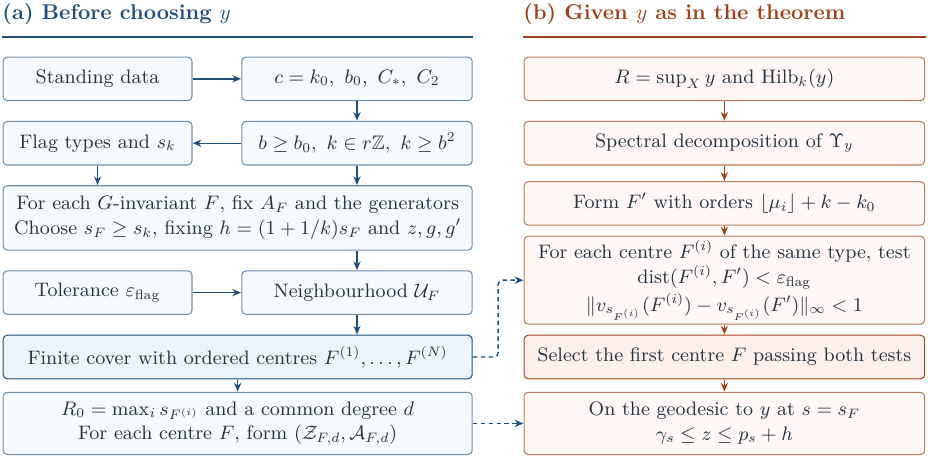}
\caption{Order of choices in \cref{thm:selection}. In (b), \(F'\in\mathcal U_F\) exactly when both tests in \eqref{eq:open} hold. For \cref{thm:main-selection}, prescribe \(S_k\) before choosing \(s_F\) and use the models before base change.}\label{fig:choice-dependencies}
\end{figure}

The table below and \cref{fig:choice-dependencies} show which choices are fixed before \(y\) is known.
For fixed standing data (\S\ref{sec:standing-data}), \(\Psi_k\) in
\eqref{eq:selection-bounds} depends only on \(k\). The prescribed \(S_k\) and the flag tolerance can
affect the centres and hence \(N,R_0,d\). We give no effective bounds for \(s_F,N,R_0,d\).

\medskip\noindent
For \cref{thm:main-selection}, take \(k_{\min}=b_0^2\),
\(b=\lfloor\sqrt{k}\rfloor\), \(\varepsilon_{\mathrm{flag}}=1\) and
\(C=3C_*\) with \(C_*\) from \cref{thm:selection}.

\medskip\noindent
For the existence proofs, choose an admissible \(k\) with \((1+\delta)\Psi_k<\delta/2\)
and set \(S_k=k\) (\cref{sec:no-escape}).

\medskip\noindent
For \cref{cor:distant-potential}, first choose \(C_{\mathrm q}\) large enough for all
three estimates, then increase \(b_0\) so that \(C_{\mathrm q}(1/b_0+1/b_0^2)\le1/2\).

\Needspace{24\baselineskip}
{\small
\setlength{\tabcolsep}{5pt}
\setlength{\LTpre}{\smallskipamount}
\begin{longtable}{@{}>{\raggedright\arraybackslash}p{.205\linewidth}>{\raggedright\arraybackslash}p{.52\linewidth}>{\raggedright\arraybackslash}p{.22\linewidth}@{}}
\toprule
Choice & Dependence & Source\\
\midrule
\endfirsthead
\toprule
Choice & Dependence & Source\\
\midrule
\endhead
\bottomrule
\endlastfoot
\(r,k_0,\ce,C_0\) & The standing data fix the estimates
for \(\Hilb_k\), \(\hat\fJ\) and \(\hat\fJ_T\), as well as each \(\bar\rho_j\).
& \cref{sec:standing-data,sec:s2-functionals}, \eqref{eq:extension-constants}, \eqref{eq:sup-comparison}\\[4pt]
\(b_0,C_*\) & With \(c=k_0\) fixed in \cref{sec:adjoint}, \(b_0\) and \(C_*\) depend only on the standing data.
In \cref{rem:twisted-selection}, \(c,b_0,C_*\) may also depend on \(\alpha_{\max}\).
& \cref{sec:finite-list}, \eqref{eq:gap}, \eqref{eq:norm}, \eqref{eq:direct-comparison}\\[4pt]
\(b,k,\varepsilon_{\mathrm{flag}}\) & Choose \(b\ge b_0\), \(k\in r\ZZ\) with \(k\ge b^2\)
and \(\varepsilon_{\mathrm{flag}}>0\). The degree \(k\) fixes \(N_k,\FS_0,s_k\)
and the allowed types. The constant \(C_2\) is independent of \(k\).
& \eqref{eq:spectrum}, \eqref{eq:p4-logsum}, \eqref{eq:p4-spectral}, \eqref{eq:threshold}\\[4pt]
\(A_F,s_F\) & Fix the model and generators for each \(F\), then choose \(s_F\ge s_k\). For \cref{thm:main-selection} also require \(s_F\ge\max\{S_k,4kB_F\}\).
& \cref{lem:finite-adjoint-witness}, \eqref{eq:fixed}, \cref{sec:finite-list}\\[4pt]
\(h,z,g,g'\) & The comparison parameter \(s_F\) fixes \(h=(1+1/k)s_F\). At \(s_F\), the flag \(F\) determines \(z,g\), and the chosen generators determine \(g'\).
& \eqref{eq:shift}, \eqref{eq:gaps}, \cref{sec:finite-list}\\[4pt]
\(\mathcal U_F,N\) & The flag \(F\), \(s_F\) and the tolerance define \(\mathcal U_F\). Choose a finite subcover of \(N\) sets.
& \eqref{eq:open}\\[4pt]
\(R_0,d\) & Take the maximum comparison parameter among the centres and a
common multiple of their base-change degrees. Both are independent of \(y\).
& \cref{sec:finite-list}\\
\midrule
\(F',F,s\) & \(R\) and \(\Hilb_k(y)\) determine \(F'\). Use the first centre \(F\) in the list with \(F'\in\mathcal U_F\) and set \(s=s_F\).
& \eqref{eq:measured}, \eqref{eq:open}, \cref{sec:sel-proofs}\\
\end{longtable}}

\renewcommand*{\bibfont}{\normalfont\footnotesize\linespread{1}\selectfont}
\setlength{\bibitemsep}{0pt}
\printbibliography[heading=bibintoc]
\end{document}